\documentclass[12pt]{amsart}

\usepackage{mathrsfs}
\usepackage{amsmath,amssymb,enumerate,tikz}
\usepackage{amsfonts}
\usepackage{booktabs}
\usepackage[colorlinks=true,linkcolor=red,anchorcolor=blue,
citecolor=green,CJKbookmarks=True,   pagebackref=true]{hyperref}
\usepackage{appendix}

\usepackage{xypic}
\usepackage[]{mdframed}%to box text
\usepackage[T1]{fontenc}
\usepackage{csquotes}
\usepackage{soul, xcolor, todonotes, easyReview}

\usepackage{pgfplots}
\pgfplotsset{compat=1.15}
\usetikzlibrary{arrows}
\definecolor{xdxdff}{rgb}{0.49019607843137253,0.49019607843137253,1.}
\definecolor{ududff}{rgb}{0.30196078431372547,0.30196078431372547,1.}
\tikzset{
	degcircle/.style={draw, line width=0.5pt},
	degedge/.style={draw, line width=0.5pt},
	degpoint/.style={circle, fill=black, inner sep=1.0pt},
	deglabel/.style={font=\normalsize}
}
\usepackage{subcaption}

\usetikzlibrary{arrows.meta,calc}
\usepackage{adjustbox}
\definecolor{collarblue}{RGB}{132,185,222}
\definecolor{collarred}{RGB}{244,143,148}

\definecolor{myblue}{RGB}{35,110,155}
\newcommand{\crossmark}[2]{%
	\draw[#2,line width=0.75pt]
	($(#1)+(-0.075,-0.075)$)--
	($(#1)+(0.075,0.075)$);
	\draw[#2,line width=0.75pt]
	($(#1)+(-0.075,0.075)$)--
	($(#1)+(0.075,-0.075)$);
}

\theoremstyle{plain}
\newtheorem{theorem}{Theorem}[section]
\newtheorem{lemma}[theorem]{Lemma}
\newtheorem{corollary}[theorem]{Corollary}

\newtheorem{theoremmaina}{Theorem}

\newtheorem{theoremmainb}{Theorem}

\newtheorem{theoremmainc}{Theorem}

\newtheorem{definition}[theorem]{Definition}

\newtheorem{proposition}[theorem]{Proposition}

\theoremstyle{definition}
\newtheorem{remark}[theorem]{Remark}
\newtheorem{question}[theorem]{Question}

\newtheorem{convention}{Convention}

\newtheorem{fact}[theorem]{Fact}

\newcounter{consta}

\newcounter{constb}[section]

\newcounter{constc}

\newcounter{constA}

\newcommand{\tec}{Teichm\"uller }

\newcommand{\C}{\mathscr{C}}
\newcommand{\T}{\mathcal{T}}
\newcommand{\M}{\mathcal{M}}

\newcommand{\R}{\mathcal{R}}
\newcommand{\Z}{\mathbb{Z}}

\newcommand{\dis}{\textup{dis}}
\newcommand{\GH}{Gromov\hbox{}--\allowbreak{}Hausdorff }

\newcommand{\Mod}{\mathrm{Mod}}
\renewcommand{\P}{\mathcal{P}}

\newcommand{\diam}{\textup{diam}}
\newcommand{\vol}{\mathrm{vol}}
\newcommand{\CC}{\mathcal{C}}
\newcommand{\SCC}{\mathcal{S}}	
\newcommand{\Out}{\textup{Out}(\mathbb{F}_{n})}
\newcommand{\F}{\mathcal{F}}
\newcommand{\G}{\mathcal{G}}
\renewcommand{\c}{\circ}
\newcommand{\id}{\mathrm{id}}

\renewcommand{\Re}{\mathrm{Re\,}}

\newcommand{\sys}{\mathrm{sys}}

\newcommand{\Thin }{\mathrm{Thin}}

\newcommand{\arcsinh}{\mathrm{arcsinh}~}

\title[Gromov--Hausdorff metric and Teichm\"uller metric]
{Large-scale comparison between Gromov--Hausdorff metric and Teichm\"uller metric on moduli space}

\author{Jupeng Cao}
\date{\today}

\address{Jupeng Cao\\ School of mathematics, South China University of Technology, 510641, Guangzhou, China}
\email{macaojupeng@mail.scut.edu.cn}

\begin{document}
	
	\begin{abstract}
		Let $S=S_{g,p}$ be an oriented genus $g$ surface with $p$ punctures satisfying $2-2g-p<0$. Denote by $\mathcal{M}_{g,p}$ the moduli space of hyperbolic structures on $S$. By constructing a coarse model for $\M_{g,p}$ equipped with the Gromov--Hausdorff (pseudo)metric, we prove that the Gromov--Hausdorff metric is quasi-isometric to the \tec metric on $\mathcal{M}_{g,p}$ if and only if $g=0$ or $(g,p)\in \{(1,1),(1,2),(2,0)\}$. Along the way, we give a new proof of quasi-isometry between the Teichm\"uller metric and the length-spectrum metric on the moduli spaces above. Separately, we construct a coarsely Lipschitz, almost-onto map from $\mathcal{M}_{g,0}$ to the quotient of Outer space by $\mathrm{Out}(\mathbb{F}_{g})$.
		 
		
	\end{abstract}
	\maketitle
	
	\section{Introduction}
	\subsection{Motivation}
	A rich family of metrics live on \tec space and are invariant under the action of mapping class group:
	\tec metric, Bergman metric, Carath\'edory metric, McMullen metric, K\"ahler--Einstein metric, asymptotic Poincar\'e metric, Ricci metric and perturbed Ricci metric. All of them are mutually bi-Lipschitz equivalent \cite{MR2156494,MR2128436}. Moreover, in terms of ratios of hyperbolic length of curves, Thurston \cite{MR4554454} introduced an asymmetric Finsler metric called the Thurston metric, which extends to \tec spaces of surfaces with boundary \cite{MR2893480,MR2726215,MR2643408}. The  max-symmetrization of Thurston metric is called the length-spectrum metric. Although Rafi and Choi \cite{MR2377122} constructed examples showing that length-spectrum metric $d_{\mathrm{L}}$ is not quasi-isometric to \tec metric $d_{\mathrm{T}}$ on \tec space, Liu and Su \cite{MR2861539} established the following comparison on moduli space.
	
	\begin{theorem}[\cite{MR2861539}]
		The \tec metric is quasi-isometric to the length-spectrum metric on moduli space.
		\label{thm:Liu_Su}
	\end{theorem}
	Combining these results, all of these well-studied metrics are pairwise quasi-isometric on moduli space. However, the large-scale geometry of the \textit{\GH metric} $d_{\mathrm{GH}}$ on moduli space remains unclear. Introduced by Gromov to prove the celebrated polynomial growth theorem \cite{MR623534} in geometric group theory, this metric measures the coarsest difference between general metric spaces and has become a fundamental tool in metric geometry and Riemannian geometry, particularly in the study of convergence, compactness and collapsing phenomena. In \tec theory, Wolf \cite{MR1326987} proved that every divergent sequence of hyperbolic surfaces has a subsequence converging to an $\mathbb{R}$-tree equipped with a small isometric action of $\pi_{1}(S)$ in the equivariant \GH topology. It is natural to ask:
	\begin{question}
		Does the \GH metric lie in the same quasi-isometry class as this family of metrics? 
	\end{question}
	
	We resolve this question for the moduli spaces $\M_{g,p}$ of hyperbolic structures on an oriented genus $g$ surface $S$ with $p$ punctures, up to orientation-preserving isometry.
	\begin{theoremmaina}
		\label{thm:dL_le_dGH}
		The following are equivalent:
		\begin{enumerate}[(i)]
			\item The identity map
			$\id: (\M_{g,p},d_{\mathrm{GH}})\to (\M_{g,p},d_{\mathrm{T}})$ is a quasi-isometry.
			\item $\id: (\M_{g,p},d_{\mathrm{GH}})\to (\M_{g,p},d_{\mathrm{L}})$ is a quasi-isometry.
			\item $g=0$ and $p\ge 3$, or $(g,p)\in \{(1,1),(1,2),(2,0)\}$.
		\end{enumerate}
	\end{theoremmaina}
	Since our proof does not rely on the theorem of Liu and Su, Theorem \ref{thm:dL_le_dGH} yields a new proof of Theorem \ref{thm:Liu_Su} on $\M_{g,p}$ for $g=0$ and $p\ge 3$ or $(g,p)\in \{(1,1),(1,2),(2,0)\}$.
	
	The proof of Theorem \ref{thm:dL_le_dGH} proceeds in two parts. Proposition \ref{prop:quasi_isometry_wrong} proves $(i)\implies (iii)$ and $(ii)\implies(iii)$, while Proposition \ref{prop:quasi_isometry_punctured_case} establishes the reverse implications $(iii)\implies (i)$ and $(iii)\implies(ii)$.
	\begin{proposition}
		If $(g,p)\notin \{(1,1),(1,2),(2,0)\}$ and $g\neq 0$, then neither of the identity maps $ (\M_{g,p},d_{\mathrm{GH}})\to (\M_{g,p},d_{\mathrm{T}})$ and $ (\M_{g,p},d_{\mathrm{GH}})\to (\M_{g,p},d_{\mathrm{L}})$ is a quasi-isometry.
		\label{prop:quasi_isometry_wrong}
	\end{proposition}
	\begin{proposition}
		If $g=0$ and $p\ge 3$ or $(g,p)\in \{(1,1),(1,2),(2,0)\}$, then \GH metric, length-spectrum metric and \tec metric are pairwise quasi-isometric on $\M_{g,p}$.
		\label{prop:quasi_isometry_punctured_case}
	\end{proposition}
	
	\subsection{Idea of the proof}
	The idea is to turn a hyperbolic surface into the dual graph of one of its shortest pants decompositions, where by `shortest' we mean that the maximal length of these pants curves is minimal among all pants decompositions (see \S~\ref{subsec:graphmodel} for the dual graph and the associated edge lengths).  Using these graphs, Chan-Galatius-Payne \cite{MR4280867} computed topological invariants of moduli spaces, and Rafi-Tao \cite{MR3079261} computed the growth rate of \tec diameter for thick parts of $\M_{g,p}$.
	
	We collect all dual graphs of shortest pants decompositions into $\G_{g,p}$ and use thick-thin decompositions of hyperbolic surfaces to show that $\G_{g,p}$ is a coarse model for $(\M_{g,p},d_{\mathrm{GH}})$. Given $\sigma\in \M_{g,p}$, let $G_{\sigma}\in \G_{g,p}$ be the dual graph of one of its shortest pants decompositions. Lemma \ref{lem:cor_thickthin_decom} shows that there is a constant $C$ depending only on $S$ such that $d_{\mathrm{GH}}(G_{\sigma} ,\sigma)\le C/2$. Consequently, although shortest pants decompositions on a surface may be not unique, their dual graphs are uniformly close. Define $G_{\tau}$ for $\tau\in \M_{g,p}$ similarly. Then
	\[
	\bigg| d_{\mathrm{GH}}(G_{\sigma},G_{\tau})-d_{\mathrm{GH}}(\sigma,\tau)\bigg|\le C,
	\]
	which reduces
	the \GH distance between surfaces to the graph case. Via the coarse model, we prove that \GH metric $d_{\mathrm{GH}}$ is coarsely bounded above by length-spectrum metric $d_{\mathrm{L}}$. It follows from Wolpert's inequality $d_{\mathrm{L}}\le 2 d_{\mathrm{T}}$ \cite[Lemma~12.5]{MR2850125} that $d_{\mathrm{GH}}$ is also coarsely bounded by $d_{\mathrm{T}}$.
	\begin{theoremmainb}
		\label{thm:dgh_le_dl}
		There exist constants $C,D$ depending only on the topology of $S$ such that for any $\sigma,\tau\in \M_{g,p}$,
		\[
		d_{\mathrm{GH}}(\sigma,\tau)\le C d_{\mathrm{L}}(\sigma,\tau)+D.
		\]	
	\end{theoremmainb}
	
	However, the reverse inequality fails for most moduli spaces, yielding Proposition \ref{prop:quasi_isometry_wrong}. To see this, we construct sequences of surfaces whose dual graphs of shortest pants decompositions stay uniformly close, while their length-spectrum distances diverge. The obstruction arises from valance-two vertices in the dual graphs of certain multicurves on $S$, which prevent us from extracting the contribution of a single curve to \GH distance.
	On the remaining moduli spaces, (i) the previous obstruction disappears and (ii) every multicurve can be uniquely recovered from its dual graph up to the action of mapping class group. By developing a series of lemmas to estimate a lower bound for \GH distance between general graphs, we formulate a quasi-isometry criterion (Theorem \ref{thm:quasi_isometry_criterion}), which states that (i) and (ii) capture all obstructions to quasi-isometry, yielding Proposition \ref{prop:quasi_isometry_punctured_case} and completing the proof of Theorem \ref{thm:dL_le_dGH}. The above arguments also yield the following comparison.
	\subsection{Coarsely Lipschitz map to moduli space of graphs}
	Let $\mathcal{X}_{g}$ be
	the space of isometry classes of metric graphs of rank $g\ge 2$ with unit total length, which is naturally the quotient of Outer space by the outer automorphism group of the free group (see \cite{MR830040}). A well-studied metric on $\mathcal{X}_{g}$ is the Lipschitz metric,  analogous to Thurston metric for surfaces. Its max-symmetrization is the length-spectrum metric $d_{\mathrm{L}}$. 
	
	We define a map $\widehat{\Psi}:(\M_{g},d_{\mathrm{L}})\to (\mathcal{X}_{g},d_{\mathrm{L}})$ by sending a hyperbolic surface to the dual graph of one of its shortest pants decompositions, rescaled to unit total length. Although shortest pants decompositions on a surface may be not unique, their dual graphs form a bounded subset of $\mathcal{X}_{g}$, which can be inferred by the following:
	\begin{theoremmainc}
		\label{thm:Psi_hat_coarsely_Lip}
		The map $\widehat{\Psi}$ is coarsely Lipschitz, i.e. there exist constants $C$ and $D$ depending only on $g$ such that for all $\sigma,\tau\in \M_{g}$,
		\[
		d_{\mathrm{L}}(\widehat{\Psi}(\sigma),\widehat{\Psi}(\tau))\le C d_{\mathrm{L}}(\sigma,\tau)+D.
		\]
	\end{theoremmainc}
	\begin{remark}
		As a byproduct of Theorem \ref{thm:dgh_le_dl}, the fiber of $\widehat{\Psi}$ at any cubic graph is unbounded (see \S~\ref{sec:relation_with_graph}). Hence $\widehat{\Psi}$ is not a quasi-isometry.
	\end{remark}
	
	\begin{remark}
		Since \GH metric can \textit{not} distinguish a hyperbolic surface from its orientation-reversed copy, it is natural to work on the \textit{unoriented moduli space} $\M^{\pm}_{g,p}$, which is the quotient of $\mathcal{M}_{g,p}$ by the orientation-reversing involution. Although the \GH distance may be infinite between general non-compact spaces, we prove in \S~\ref{sec:large_scale_g_ge_3} that $(\M_{g,p}^{\pm},d_{\mathrm{GH}})$ is a metric space and hence $d_{\mathrm{GH}}$ defines a pseudometric on $\mathcal{M}_{g,p}$. In fact, our results all carry over to $\mathcal{M}^{\pm}_{g,p}$.
		\label{rmk:dGHsemimetric_onM}
	\end{remark}
		
		\subsection{Organization of the paper} In Section \ref{sec:background}, we collect preliminary facts and lemmas. In Section \ref{sec:large_scale_g_ge_3}, we prove Theorem \ref{thm:dgh_le_dl} and Proposition \ref{prop:quasi_isometry_wrong}. In Section \ref{sec:large_scale_genus_2}, we develop lemmas to bound from below the \GH distance between graphs and formulate a quasi-isometry criterion (Theorem \ref{thm:quasi_isometry_criterion}). Section \ref{sec:punctured_cases} applies this criterion to the remaining moduli spaces, finishing the proof of Theorem \ref{thm:dL_le_dGH}. Section \ref{sec:relation_with_graph} compares length-spectrum metrics on $\M_{g}$ and $\mathcal{X}_{g}$ and proves Theorem \ref{thm:Psi_hat_coarsely_Lip}.
		
		\noindent \textbf{Declaration of AI use.} DeepSeek was used to correct grammatical errors. The author verified the final proofs and takes full responsibility for the content of the paper.
		
		\noindent \textbf{Acknowledgments.}
		I would like to thank Professor Xiping Zhu for suggesting this problem. I am grateful to my advisor Huiping Pan for his careful reading of this manuscript and helpful discussions. This work is supported by the National Natural Science Foundation of China, NSFC No.~12631004 and 12626205.
		%%%%%%%%%%%%
		\section{Preliminaries}
		\label{sec:background}
		\subsection{\GH metric}
		Let $(X,d_{X})$ and $(Y,d_{Y})$ be metric spaces. For any subset $\R\subset X \times Y$, define its distortion by
		\[
		\dis(\R)=\sup_{(x,y),(x',y')\in \mathfrak{R}} |d_{X}(x,x')-d_{Y}(y,y')|.
		\]
		A subset $\R \subset X\times Y$ is a \textit{correspondence} if the projections to $X$ and $Y$ are both surjective. The \textit{\GH distance} can be given by 
		\[
		d_{\mathrm{GH}}(X,Y)=\frac 1 2\inf\big\{\dis(\R):\R \text{ is a correspondence between $X$ and $Y$} \big\},
		\]
		It follows immediately from the definition that $d_{\mathrm{GH}}$ is symmetric and satisfies the triangle inequality, though it may be $0$ or $\infty$, and that $d_{\mathrm{GH}}(X,Y)\ge |\diam(X)-\diam(Y)|/2$ whenever $X$ or $Y$ is bounded. Particularly, if $X$ is a point or $X,Y$ are both circles, the equality holds.
		
		For $\epsilon\ge 0$, a map $f:X\to Y$ is an \textit{$\epsilon$-isometry} if $\dis(f)\le \epsilon$ and $Y$ is contained in the $\epsilon$-neighborhood of $f(X)$, where $\dis(f)$ is defined as the distortion of $\{(x,f(x))|x\in X\}$. Since an $\epsilon$-isometry is automatically a correspondence with distortion at most $3\epsilon$, we deduce the following.
		\begin{lemma}
			An $\epsilon$-isometry from $X$ to $Y$ implies  $d_{\mathrm{GH}}(X,Y)\le 2\epsilon$.
		\end{lemma}
		Conversely, given a correspondence $\R$  with $\dis(\R)\le \epsilon$, we obtain a $\epsilon$-isometry $f:X\to Y$ by choosing $f(x)$ with $(x,f(x))\in \R$ for each $x\in X$. More details on \GH metric can be found in \cite{MR1835418}.
		
		\subsection{Curves and generalized $Y$-pieces}
		Let $S=S_{g,p}$ be an oriented surface of genus $g$ with $p$ punctures satisfying $2-2g-p<0$. A \textit{curve} on $S$ is an unoriented essential simple closed curve, i.e. not homotopic to a point or a puncture. Denote by $\SCC$ the set of homotopy classes of all curves on $S$. A \textit{multicurve} is a collection of distinct homotopy classes of pairwise disjoint curves on $S$. A \textit{pants decomposition} is a maximal multicurve with respect to inclusion. Fixing a hyperbolic metric, every multicurve is identified with its unique geodesic representative.
		
		A \textit{generalized $Y$-piece} is a complete finite-area hyperbolic surface whose interior is homeomorphic to a thrice-punctured sphere.
		
		\subsection{\tec space and Moduli space}\label{subsec:tec_moduli_space}
		A \textit{marked Riemann surface} is a pair $(X,f)$, where $X$ is a Riemann surface and $f:S\to X$ is an orientation-preserving homeomorphism. Two marked Riemann surfaces $(X,f)$ and $(X',f')$ are called equivalent if there exists a conformal map $\phi:X\to X'$ homotopic to $f'\circ f^{-1}$. The \textit{\tec space} $\T_{g,p}$ is defined as the space of equivalence classes of marked Riemann surfaces. We often simply write $\sigma$ and $\tau$ for $(X,f)$ and $(X',f')$.
		
		The \textit{\tec metric} is defined by
		\[
		d_{\mathrm{T}}(\sigma,\tau)=\frac{1}{2} \inf \log K(h),
		\]
		where $h: \sigma\to \tau$ ranges over all quasi‑conformal maps homotopic to $f'\circ f^{-1}$, and $K(h)$ denotes the maximal dilatation of $h$.
		
		Since a Riemann surface is identified with a hyperbolic surface by the Uniformization Theorem, the \textit{Thurston metric} can be defined by
		\[
		d_{\mathrm{Th}}(\sigma,\tau)
		=\sup_{[\alpha]\in \SCC}\log\frac{\ell_{\tau}(\alpha)}{\ell_{\sigma}(\alpha)},
		\]
		where $\ell_{\sigma}(\alpha)$ denotes the length of the unique geodesic representative homotopic to $f(\alpha)$ on $\sigma$. One symmetrization is the \textit{length-spectrum metric} \cite{MR2861539,MR2377122}, given by
		\[
		d_{\mathrm{L}}(\sigma,\tau)=
		\max\biggl( \sup_{[\alpha]\in \SCC}\log\frac{\ell_{\tau}(\alpha)}{\ell_{\sigma}(\alpha)},
		\sup_{[\alpha]\in \SCC}\log\frac{\ell_{\sigma}(\alpha)}{\ell_{\tau}(\alpha)}
		\biggr).
		\]
		
		The extended mapping class group $\Mod_{g,p}^{\pm}$ consists of homotopy classes of all homeomorphisms $S\to S$, whereas the mapping class group $\Mod_{g,p}$ consists only of orientation-preserving mapping classes. A mapping class $\phi=[h]$ acts on $\mathcal{T}_{g,p}$ by changing markings:
		\[
		\phi\cdot (X,f):=(X^{\phi},f\circ h^{-1}),
		\]
		where $X^{\phi}=X$ if $\phi$  is orientation -preserving, and otherwise $X^{\phi}$ is the conjugate of $X$ obtained by post-composing each conformal chart of $X$ with complex conjugation.
		
		Since the extended mapping class group acts properly discontinuously and isometrically on $\T_{g,p}$, these metrics descend to $\M_{g,p}\overset{\Delta}{=}\T_{g,p}/\Mod_{g,p}$ and $\M_{g,p}^{\pm}\overset{\Delta}{=}\T_{g,p}/\Mod_{g,p}^{\pm}$. All metric notations carry over.
		
		Given a hyperbolic surface $\sigma$, any shortest simple closed geodesic on $\sigma$ is called a systole and its length is denoted by $\sys(\sigma)$. By definition,
		\begin{equation}
			d_{\mathrm{L}}(\sigma,\tau)\ge
			\bigg |\log\frac{\sys(\tau)}{\sys(\sigma)}\bigg |
			\label{equ:sysbound}
		\end{equation}
		holds on $\M_{g,p}$, which will be used later in the proof of Proposition \ref{prop:quasi_isometry_wrong}.
		\begin{convention}
			Throughout the paper, when $p=0$, we omit the second subscript, for example $\M_{g}=\M_{g,0},\Mod_{g}=\Mod_{g,0}$.
		\end{convention}
		%%%%%%%%%%%%%%%%%%%%%%%%%%
		\subsection{Thin regions of \tec space} 
		We now recall Minsky's theorem \cite[Theorem 6.1]{MR1390649}, which is a key ingredient in our proof.
		
		A pants decomposition $\Gamma=\{[\alpha_i]\}$ on $S$ together with so-called `seam curves' (see \cite{MR2850125}) is called a \textit{coordinate system of curves}, which gives all points in \tec space the Fenchel-Nielsen coordinates via
		\[
		\sigma\in \T_{g,p}\mapsto \bigl(\ell_{\sigma}(\alpha_i),\theta_{i}(\sigma)\bigr)_{i=1}^{r}\in \mathbb{H}^{r},
		\]
		where $r\overset{\Delta}{=}3g-3+p$ and $\theta_i$ is the so-called `twist parameter'. 
		
		For $\epsilon>0$, let $\Thin_{\epsilon}(S,\Gamma)$ be the subset of $\sigma\in \T_{g,p}$ with $\ell_{\sigma}(\alpha_i)\le \epsilon$ for all $i$. Following Minsky \cite{MR1390649}, we consider the following map
		\[
		\sigma\in \Thin_{\epsilon}(S,\Gamma) \mapsto \biggl(\theta_{i}(\sigma),\frac{1}{\ell_{\sigma}(\alpha_i)}\biggr)_{i=1}^{r}\in \mathbb{H}^{r}.
		\]
		We give $\mathbb{H}$ the Poincar\'e metric $(dx^2+dy^2)/y^2$ and endow $\mathbb{H}^{r}$ with the sup metric $d_{\textnormal{sup}}$. The special case of Minsky's product region theorem \cite{MR1390649} is as follows.
		\begin{lemma}\cite{MR1390649}
			There exists a constant $C=C(S,\epsilon)$ such that
			\[
			\bigg|d_{\mathrm{T}}(\sigma,\tau)-\frac 1 2 d_{\textnormal{sup}}\biggl(
			\biggl(\theta_{i}(\sigma),\frac{1}{\ell_{\sigma}(\alpha_i)}\biggr),\biggl(\theta_{i}(\tau),\frac{1}{\ell_{\tau}(\alpha_i)}\biggr)
			\biggr)
			\bigg|\le C,
			\]	
			for all $\sigma,\tau\in \Thin_{\epsilon} (S,\Gamma)$.
			\label{lem:Minsky_PRT}
		\end{lemma}
		
		\begin{fact}
			Bers showed that every $\sigma\in \M_{g,p}$ admits a pants decomposition where the length of every pants curve is bounded above by a constant depending only on $S$, which is called \textit{Bers' constant} and denoted by $B_{g,p}$. Buser \cite{MR2742784} gave explicit upper and lower bounds for $B_{g,p}$. Recently, Parlier \cite{MR4743819} gave a short and simple proof of $B_{g,p}\le 2\pi(2g-2+p)$ by induction on the area of a surface. Define $ \epsilon_0\overset{\Delta}{=}w(B_{g,p})$.
			\label{fact:Bers_const}
		\end{fact}
		
		\begin{definition}
			A subspace $X\subset Y$ is said to be a \textit{$C$-net} of $Y$ if $Y$ is contained in the $C$-neighborhood of $X$.
			\label{def:net}
		\end{definition}
		
		Lemma \ref{lem:Minsky_PRT} combined with Fact \ref{fact:Bers_const} gives a direct corollary:
		\begin{corollary}
			\label{cor:corofPRT}
			The union of $\Thin_{1} (S,\Gamma)$ over all pants decompositions is a \textit{$C$-net} of $\T_{g,p}$ for some $C=C(S)$ (see \cite[Lemma 6]{MR2581831}).
		\end{corollary}
		
		\subsection{Thick-thin decomposition of hyperbolic surfaces}\label{subsec:thickthindecomposition}
		Let $\sigma\in \T_{g,p}$. The \textit{collar neighborhood} of a simple closed geodesic $\gamma$ is 
		\[
		\mathscr{C}_\sigma(\gamma)
		=\bigg\{p\in\sigma \,|\, d_\sigma(p,\gamma) \le w(\ell_{\sigma}(\gamma))
		\bigg\},
		\]
		where $w(\ell)=\arcsinh
		\frac{1}{\sinh(\ell/2)}$. It admits a parametrization $\mathbb{R}/\Z\times\allowbreak [-w(\ell_{\sigma}(\gamma)),w(\ell_{\sigma}(\gamma))]$ with Riemannian metric $\cosh^2 (\rho )\,\ell^2_{\sigma}(\gamma)dt^2+d\rho^2$. Each puncture $q$ has a \textit{cusp neighborhood} $\C_{\sigma}(q)$ bounded by a horocycle of length two, which admits a parametrization
		\[
		\{z\in \mathbb{C}: \Re z >1/2\}/\left\langle z\mapsto z+i \right\rangle
		\]
		equipped with hyperbolic metric $({|dz|}/\Re z)^2$ (see \cite[\S~3.8]{MR2245223}).
		
		Hyperbolic surfaces with short curves admit \textit{thick-thin decompositions}. Let $\{\alpha_1,\cdots,\alpha_k\}$ be the collection of all simple closed geodesics on $\sigma$ of length at most $2\arcsinh 1$. Then (i) $\alpha_1,\dots,\alpha_k$ are pairwise disjoint, (ii) each point outside the union of all collar neighborhoods $\C_{\sigma}(\alpha_{i})$ and cusp neighborhoods $\C_{\sigma}(q)$ has injective radius at least $\arcsinh 1$ (see \cite[Theorem~4.1.6]{MR2742784}). The union is called the \textit{thin} part of $\sigma$ and its complement is called the \textit{thick} part of $\sigma$.
		
		\begin{definition}
			A pants decomposition $\{[\alpha_{i}]\}$ is called a shortest pants decomposition on $\sigma$ if $\max_{i} \ell_{\sigma}(\alpha_i)$ is minimal among all pants decompositions.
		\end{definition}
		\begin{remark}	\label{rmk:Gammauiniqueshortest}
			Let $\Gamma=\{[\alpha_i]\}$ be a pants decomposition on $\sigma$.
			\begin{itemize}
				\item If $\Gamma$ is a shortest pants decomposition on $\sigma$, then any curve not in $\Gamma$ has length greater than $2\epsilon_0$, since it crosses some collar neighborhood $\C_{\sigma}(\alpha_i)$ of width at least $ \epsilon_0$ (see Fact \ref{fact:Bers_const}).
				\item If each $\alpha_{i}$ has length at most  $2\arcsinh 1$, then it admits a collar neighborhood of width at least $\arcsinh 1$ and hence $\Gamma$ is the unique shortest pants decomposition on $\sigma$.
			\end{itemize}
		\end{remark}
		
		Let $\Gamma=\{[\alpha_{i}]\}$ be a shortest pants decomposition on $\sigma$. Each boundary component of $\C_{\sigma}(\alpha_i)$ has length $\ell_{\sigma}(\alpha_i)\cosh(w(\ell_{\sigma}(\alpha_i)))\le B_{g,p}+2$. To
		avoid confusion with the thick part, every complementary component of the union of all collar neighborhoods $\C_{\sigma}(\alpha_{i})$ and cusp neighborhoods $\C_{\sigma}(q)$ is called a \textit{fat component}.  Applying the hyperbolic trigonometry formula \cite[p.~454, 2.3.4(i)]{MR2742784}, we see that for a fat component $\P$, the distance between any two distinct boundary components is bounded above by $B_{g,p}+2$. Therefore the diameter of $\P$ is less than $2(B_{g,p}+2)$.
		
		\subsection{Outer space}\label{subsec:Outer_space}
		A graph is a connected one-dimensional finite CW-complex, where an edge is called simple if its endpoints are distinct, otherwise it is a loop.
		Let $R_n$ be the rose graph with $n\ge 2$ petals, i.e. a graph with one vertex and $n$ loops. For a graph $G$, denote by $V(G)$ the set of vertices and by $E(G)$ the set of edges. A \textit{marking} of a graph $G$ without vertices of valence one or two is a homotopy equivalence $f:R_n\to G$. A \textit{metric} on $G$ is a function $\ell:E(G)\to \mathbb{R}_{>0}$, making $G$ a geodesic space. For a metric graph $G$, denote the length of $e\in E(G)$ by $\ell_{G}(e)$ or $\ell_{e}$ for short and define the \textit{volume} $\vol(G)$ as $\sum_{e}\ell_{G}(e)$. The \textit{Outer space} $CV_n$ is defined by
		\[
		CV_n:=\{(G,f)|f:R_{n}\to G \text{ is a marking and } \vol(G)=1\}/\sim,
		\] 
		where $(G,f)\sim (G',f')$ if there exists an isometry $g:G\to G'$ such that $g\circ f$ and $f'$ are homotopic. 
		
		\subsubsection{Action of $\Out$}
		Denote by $\CC$ the set of non-trivial conjugacy classes of the fundamental group $\pi_{1}(R_{n})$. Let $\Out$ denote the outer automorphism group of $\pi_{1}(R_{n})$. Every $\varphi\in \Out$ acts on $CV_{n}$ by $\varphi\cdot (G,f):=(G,f\circ \phi)$, where $\phi:R_n\to R_n$ is a homotopy equivalence such that $\phi(\alpha)$ is in the homotopy class $\varphi([\alpha])$ for every $[\alpha]\in \CC$. Let $\mathcal{X}_{n}$ denote the quotient of the Outer space $CV_{n}$ by $\Out$.
		
		\subsubsection{Geometry of Outer space} For any metric graph and a non-trivial closed curve $\alpha$ on it, let $\alpha'$ be the shortest one among curves homotopic to $\alpha$. Such $\alpha'$ is called a geodesic representative of $\alpha$, which is unique up to reparametrization. The \textit{Lipschitz metric} on $CV_n$ is 
		\[
		d_{\mathrm{Th}}(G,G')=\sup_{[\alpha]\in \CC} \log \frac{\ell_{G'}(\alpha)}{\ell_{G}(\alpha)},
		\]
		where $\ell_{G}(\alpha)$ denotes the length of the unique geodesic representative of $f(\alpha)$. We use the notation $d_{\mathrm{Th}}$ in analogy with Thurston metric on \tec space. The Lipschitz metric is also asymmetric and Finsler \cite{MR2863547}. We define the \textit{length-spectrum metric} by
		\[
		d_{\mathrm{L}}(G,G')\overset{\Delta}{=} \log \max \biggl(
		\sup_{[\alpha]\in \CC}\frac{\ell_{G'}( \alpha)}{\ell_{G}(\alpha)} ,\sup_{[\alpha]\in \CC} \frac{\ell_{G}(\alpha)}{\ell_{G'}(\alpha)}
		\biggr).
		\]
		Since length-spectrum metric is $\Out$-invariant, it descends to the quotient $\mathcal{X}_n$. For more details on Outer space, we refer to \cite{MR3329728,MR2839451}.
		\section{Failure of quasi-isometry on most moduli spaces}
		\label{sec:large_scale_g_ge_3}
		In this section, we prove Theorem \ref{thm:dgh_le_dl} and give examples showing that $d_{\mathrm{GH}}$ is quasi-isometric to neither $d_{\mathrm{L}}$ nor $d_{\mathrm{T}}$ on most moduli spaces (Proposition \ref{prop:quasi_isometry_wrong}). We begin with a coarse model for $(\M_{g,p},d_{\mathrm{GH}})$.
		
		\subsection{Graph model for moduli space}
		\label{subsec:graphmodel}
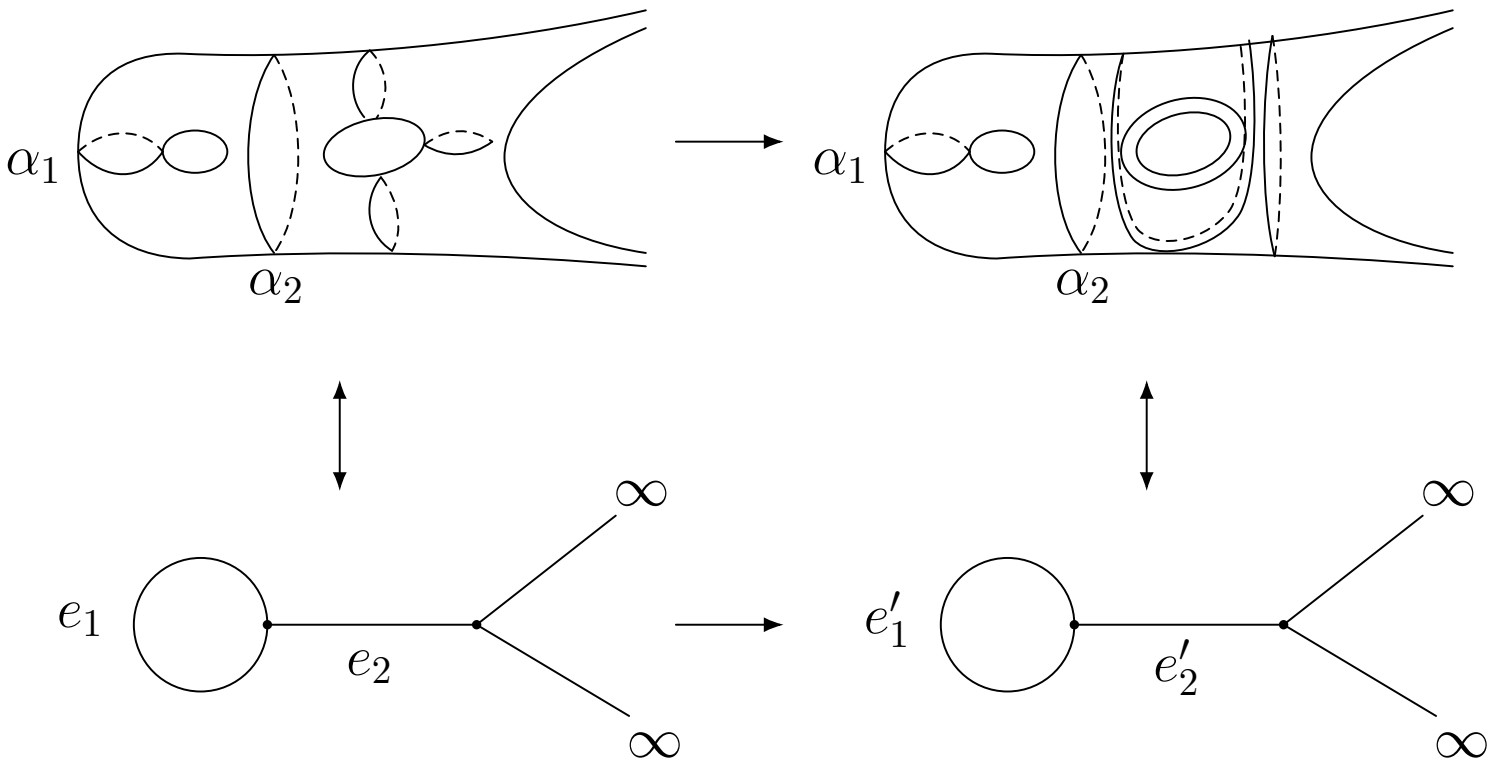
\begin{figure}[htbp]
			\centering
			
			\resizebox{0.8\linewidth}{!}{
				\begin{tikzpicture}[
					line cap=round,
					line join=round,
					surface/.style={
						draw=black,
						line width=0.5pt
					},
					curve/.style={
						draw=black,
						line width=0.5pt
					},
					hidden/.style={
						draw=black,
						line width=0.5pt,
						dashed,
						dash pattern=on 2.5pt off 2pt
					},
					graphline/.style={
						draw=black,
						line width=0.5pt
					},
					vertex/.style={
						circle,
						fill=black,
						inner sep=0pt,
						minimum size=2.4pt
					},
					arrow/.style={
						-{Latex[length=1.8mm]},
						line width=0.5pt
					},
					doublearrow/.style={
						{Latex[length=1.7mm]}-{Latex[length=1.7mm]},
						line width=0.5pt
					},
					lab/.style={
						font=\large
					}
					]
					
					%================================================
					% Common surface outline
					%================================================
					
					\newcommand{\surfaceoutline}{%
						% Upper outer boundary
						\draw[surface]
						(0,0)
						.. controls (0,0.62) and (0.38,0.90) ..
						(0.95,0.88)
						.. controls (2.25,0.82) and (3.85,0.98) ..
						(5.10,1.27);
						
						% Lower outer boundary
						\draw[surface]
						(0,0)
						.. controls (0,-0.62) and (0.38,-0.95) ..
						(1.00,-0.96)
						.. controls (2.25,-0.87) and (3.85,-0.92) ..
						(5.10,-1.03);
						
						% Inner right boundary
						\draw[surface]
						(5.10,1.11)
						.. controls (4.29,0.77) and (3.83,0.34) ..
						(3.83,-0.05)
						.. controls (3.83,-0.43) and (4.29,-0.79) ..
						(5.10,-0.91);
						
						% Small left hole
						\draw[surface]
						(1.05,0) ellipse (0.29 and 0.19);
					}
					
					%================================================
					% Common curves alpha_1 and alpha_2
					%================================================
					
					\newcommand{\commoncurves}{%
						% alpha_1: front and back
						\draw[curve]
						(0,0)
						.. controls (0.24,-0.27) and (0.58,-0.27) ..
						(0.76,0);
						
						\draw[hidden]
						(0,0)
						.. controls (0.24,0.22) and (0.58,0.22) ..
						(0.76,0);
						
						% alpha_2: front and back
						\draw[curve]
						(1.76,0.87)
						.. controls (1.45,0.43) and (1.45,-0.52) ..
						(1.76,-0.91);
						
						\draw[hidden]
						(1.76,0.87)
						.. controls (2.05,0.43) and (2.05,-0.52) ..
						(1.76,-0.91);
						
						% Labels
						\node[lab,anchor=east] at (0,-0.13) {$\alpha_1$};
						\node[lab] at (1.78,-1.21) {$\alpha_2$};
					}
					
					%================================================
					% Upper left surface
					%================================================
					
					\begin{scope}[shift={(0,0)}]
						
						\surfaceoutline
						\commoncurves
						
						% Central oval
						\draw[curve,rotate around={12:(2.66,0.04)}]
						(2.66,0.04) ellipse (0.46 and 0.25);
						
						% Upper curve
						\draw[curve]
						(2.62,0.91)
						.. controls (2.44,0.77) and (2.42,0.49) ..
						(2.57,0.31);
						
						\draw[hidden]
						(2.62,0.91)
						.. controls (2.79,0.74) and (2.80,0.49) ..
						(2.68,0.30);
						
						% Lower curve
						\draw[curve]
						(2.72,-0.23)
						.. controls (2.56,-0.43) and (2.58,-0.74) ..
						(2.82,-0.89);
						
						\draw[hidden]
						(2.72,-0.23)
						.. controls (2.89,-0.45) and (2.92,-0.72) ..
						(2.82,-0.89);
						
						% Small curve to the right of the oval
						\draw[curve]
						(3.11,0.06)
						.. controls (3.31,-0.06) and (3.53,-0.05) ..
						(3.72,0.09);
						
						\draw[hidden]
						(3.11,0.06)
						.. controls (3.31,0.22) and (3.53,0.22) ..
						(3.72,0.09);
						
					\end{scope}
					
					%================================================
					% Upper right surface
					%================================================
					
					\begin{scope}[shift={(7.25,0)}]
						
						\surfaceoutline
						\commoncurves
						
						% Left boundary of the central region
						\draw[curve]
						(2.14,0.88)
						.. controls (1.99,0.49) and (1.98,-0.46) ..
						(2.23,-0.79)
						.. controls (2.42,-1.00) and (2.99,-0.88) ..
						(3.19,-0.55)
						.. controls (3.35,-0.25) and (3.34,0.54) ..
						(3.27,1.00);
						
						% Hidden part of the central boundary
						\draw[hidden]
						(2.14,0.88)
						.. controls (2.06,0.43) and (2.06,-0.42) ..
						(2.27,-0.70)
						.. controls (2.46,-0.90) and (2.91,-0.79) ..
						(3.10,-0.52)
						.. controls (3.27,-0.25) and (3.25,0.53) ..
						(3.19,0.98);
						
						% Two nested ovals
						\draw[curve,rotate around={15:(2.68,0.07)}]
						(2.68,0.07) ellipse (0.57 and 0.40);
						
						\draw[curve,rotate around={15:(2.68,0.07)}]
						(2.68,0.07) ellipse (0.43 and 0.27);
						
						% Right boundary of the central region
						\draw[curve]
						(3.48,1.04)
						.. controls (3.38,0.52) and (3.37,-0.45) ..
						(3.50,-0.94);
						
						\draw[hidden]
						(3.48,1.04)
						.. controls (3.57,0.53) and (3.58,-0.45) ..
						(3.50,-0.94);
						
					\end{scope}
					
					%================================================
					% Horizontal arrow between surfaces
					%================================================
					
					\draw[arrow] (5.37,0.09)--(6.34,0.09);
					
					%================================================
					% Lower left dual graph
					%================================================
					
					\begin{scope}[shift={(0,-4.25)}]
						
						% Loop
						\draw[graphline] (1.10,0) circle (0.60);
						
						% Bounded edge
						\draw[graphline] (1.70,0)--(3.58,0);
						
						% Infinite edges
						\draw[graphline] (3.58,0)--(4.83,0.98);
						\draw[graphline] (3.58,0)--(4.95,-0.82);
						
						% Vertices
						\node[vertex] at (1.70,0) {};
						\node[vertex] at (3.58,0) {};
						
						% Labels
						\node[lab] at (0.02,0.05) {$e_1$};
						\node[lab] at (2.62,-0.38) {$e_2$};
						
						\node[lab] at (5.06,1.18) {$\infty$};
						\node[lab] at (5.18,-1.08) {$\infty$};
						
					\end{scope}
					
					%================================================
					% Lower right dual graph
					%================================================
					
					\begin{scope}[shift={(7.25,-4.25)}]
						
						% Loop
						\draw[graphline] (1.10,0) circle (0.60);
						
						% Bounded edge
						\draw[graphline] (1.70,0)--(3.58,0);
						
						% Infinite edges
						\draw[graphline] (3.58,0)--(4.83,0.98);
						\draw[graphline] (3.58,0)--(4.95,-0.82);
						
						% Vertices
						\node[vertex] at (1.70,0) {};
						\node[vertex] at (3.58,0) {};
						
						% Labels
						\node[lab] at (0.02,0.05) {$e_1'$};
						\node[lab] at (2.62,-0.38) {$e_2'$};
						
						\node[lab] at (5.06,1.18) {$\infty$};
						\node[lab] at (5.18,-1.08) {$\infty$};
						
					\end{scope}
					
					%================================================
					% Arrows between surfaces and graphs
					%================================================
					
					\draw[doublearrow] (2.35,-2.05)--(2.35,-3.05);
					\draw[doublearrow] (9.60,-2.05)--(9.60,-3.05);
					
					%================================================
					% Arrow between graphs
					%================================================
					
					\draw[arrow] (5.37,-4.25)--(6.34,-4.25);
					
				\end{tikzpicture}%
			}
			
			\caption{The dual graphs of the common multicurve
				$\{[\alpha_1],[\alpha_2]\}$ under different hyperbolic metrics.}
			\label{fig:surface_GH_le_dL}
		\end{figure}

		Given a multicurve $\Gamma$ on $S$, define its dual graph as follows: every component of $S\setminus\Gamma$ corresponds to a vertex, each curve in $\Gamma$ labels two half-edges incident to vertices corresponding to its adjacent components and each puncture labels one half-edge incident to the vertex corresponding to its adjacent component; two half-edges are paired into an edge if they are labeled by the same curve. The resulting graph has exactly $p$ unpaired half-edges, which are called \textit{legs}. See Figs.~\ref{fig:surface_GH_le_dL}, \ref{fig:six_degeneration} and \ref{fig:multicurve_graph_S_1_n}.
		
		Fixing a hyperbolic metric on $S$, we endow the dual graph of $\Gamma$ with a metric by assigning length $2w(\ell)$ to an edge, where $\ell$ is the length of the geodesic representative of its dual curve, assigning $\infty$ to the legs and removing their ends at infinity. Each leg is identified with the ray $[0,\infty)$.
		
		Given a graph $G$, the subgraph spanned by all bounded edges is called the  \textit{compact core} of $G$, denoted by $G_{c}$. Let $E(G)$ and $L(G)$ denote the collection of all bounded edges and legs, respectively.
		
		Denote by $\G_{g,p}$ the space of isometry classes of metric graphs of rank $g$ with $p$ legs and without vertices of valence one or two other than the ends at infinity of legs. We define the \textit{collapsing map}
		\begin{equation}
			\Psi:(\M_{g,p},d_{\mathrm{GH}})\to (\G_{g,p},d_{\mathrm{GH}})
			\label{equ:Psidef}
		\end{equation}
		by sending a hyperbolic surface to the dual graph of one of its shortest pants decompositions.
		
		Let $(X,d_{X})$ and $(Y,d_{Y})$ be metric spaces. A map $f:X\to Y$ is a \textit{$(\lambda,c)$-quasi-isometry} for some $\lambda\ge 1, c\ge 0$ if 
		\[
		\frac 1 \lambda d_{X}(x_1,x_2)-c\le  d_{Y}(f(x_1),f(x_2))\le \lambda d_{X}(x_1,x_2)+c
		\]
		for all $x_1,x_2\in X$, and $f(X)$ is a $c$-net of $Y$ (see Definition \ref{def:net}). Two metrics $d_{X}$ and $d_{X}'$ on $X$ are \textit{quasi-isometric} if $\id:(X,d_{X})\to (X,d_{X}')$ is a $(\lambda,c)$-quasi-isometry for some $\lambda,c$. A $(1,c)$-quasi-isometry is called an \textit{almost-isometry}. We shall show that $\Psi$ is an almost-isometry.
		\begin{figure}
			\centering
			\includegraphics[width=0.7\linewidth]{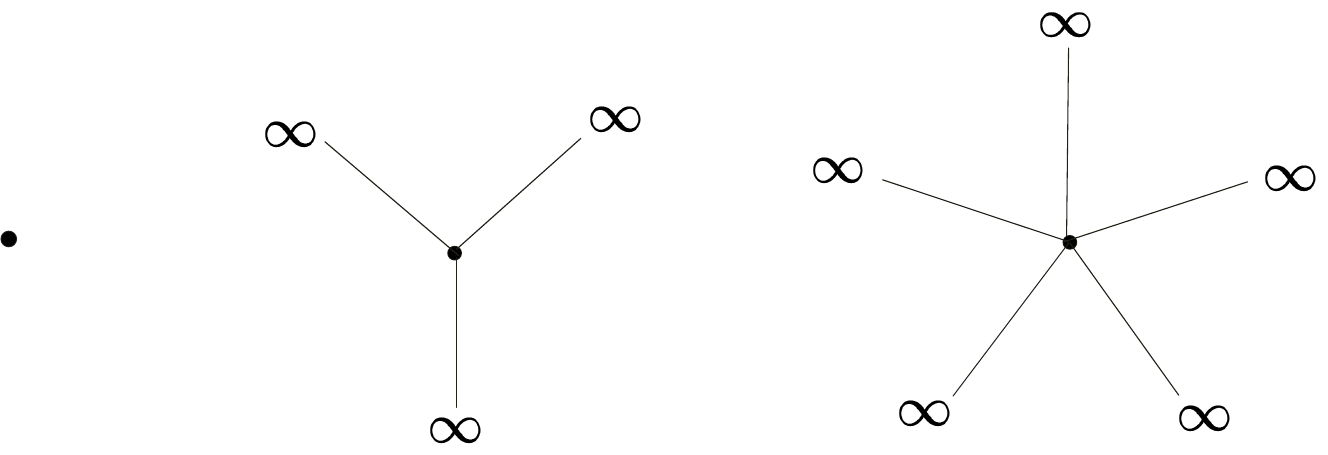}
			\caption{$k$-legged stars for $k=0,3,5$.}
			\label{fig:n_star_graph}
		\end{figure}
		\begin{definition}
			A graph consisting of one vertex and $k$ legs is called the \textit{$k$-legged star}. Such graphs are illustrated in Fig.~\ref{fig:n_star_graph}.
		\end{definition}
		
		Since graphs in $\G_{g,p}$ can collapse onto the $p$-legged star along all bounded edges as in Fig.~\ref{fig:multicurve_graph_S_1_n}, \GH distance is finite on $\G_{g,p}$. The following lemma implies that \GH distance is also finite on $\M_{g,p}$ and that $(\G_{g,p},d_{\mathrm{GH}})$ is a coarse model for $(\M_{g,p},d_{\mathrm{GH}})$.

		\begin{lemma}
		There is a constant $C=C(S)$ such that $d_{\mathrm{GH}}(\sigma,\Psi(\sigma))\le C/2$ for all $\sigma\in \M_{g,p}$. Furthermore, $\Psi$ is an almost-isometry with respect to \GH metrics.
			\label{lem:cor_thickthin_decom}
		\end{lemma}
		\begin{proof}
			Fix $\sigma\in \M_{g,p}$ and a shortest pants decomposition $\Gamma=\{[\alpha_i]\}$ on $\sigma$. Let $G$ be its dual graph. We define a map from $\sigma$ to $G$.
			
			We define an equivalence relation  $\sim$ on $\sigma$ generated by the following:
			\begin{itemize}
				\item $x,y$ lie in some collar neighborhood $ \C_{\sigma}(\alpha_i)$ and have the same image under the projection $(t,\rho)\in \C_{\sigma}(\alpha_i)\mapsto (0,\rho)\in \C_{\sigma}(\alpha_i)$.
				\item $x,y$ both lie in some cusp neighborhood $\C_{\sigma}(q)$ and have the same image under $u+iv\in \C_{\sigma}(q)\mapsto u\in \C_{\sigma}(q)$.
				\item $x,y$ both lie in some fat component.
			\end{itemize}
			
			The quotient space $\sigma/\sim$ is naturally identified with $G$ and the metric of $G$ pulls back to $\sigma/\sim$. Define $\pi:\sigma\to \sigma/\sim$ to be the quotient map. Thick-thin decomposition yields
			\[
			d_{\mathrm{GH}}(G,\sigma)\le \frac{\dis(\pi)} {2}\le\frac 1 2 [ (3g-3+p)(\frac{B_{g,p}}{2}+1) +2+(2g-2+p) (2B_{g,p}+4)],
			\]
			where the error terms come from the distortions on collar neighborhoods, cusp neighborhoods and fat components, respectively. 
			
			Moreover, it remains to show that $\Psi(\M_{g,p})$ is a $c$-net for some $c$. Fix a cubic\footnote{that is, all vertices  have valence three except the ends at infinity of legs.} graph $H\in\G_{g,p}$ with each edge length at least $c':=2\arcsinh 1$. For every vertex $v\in V(H)$ incident to three (half-)edges $e_1,e_2,e_3$, define $Y_{v}$ as the generalized $Y$-piece with boundary lengths $\{w(\ell_{e_i})\}$. For every edge $e$ joining some $v_1,v_2\in V(H)$, glue $Y_{v_1},Y_{v_2}$ along the two boundary components corresponding to $e$ with zero twists. As $e$ ranges over all edges, gluing yields a hyperbolic surface $\tau=\bigsqcup_{v\in V(H)} Y_{v}/\sim$ with $p$ punctures. Computing the Euler characteristic shows that $\tau\in \M_{g,p}$. Note that $H$ is exactly the dual graph of a pants decomposition $\Gamma$ on $\tau$. Since $\ell_{e}\ge c'$ for each $e\in E(H)$, each dual curve has length at most $c'$. By Remark \ref{rmk:Gammauiniqueshortest}, $\Gamma$ is the unique shortest pants decomposition on $\tau$ and thus $H\in \Psi(\M_{g,p})$. For any graph $H'\in \G_{g,p}$, we split each vertex of valence $d>3$ into a tree of valence-three vertices joined by new edges of length $c'$ and stretch all edges of length $<c'$ to length $c'$, which yields a cubic graph $H''\in \Psi(\M_{g,p})$ with $d_{\mathrm{GH}}(H',H'')\le rc'$, where $r=3g-3+p$. Hence $\Psi(\M_{g,p})$ is a $(rc')$-net of $\G_{g,p}$. 
			
			By the above, $\Psi$ is an almost-isometry.
		\end{proof}
		
		As noted in Remark \ref{rmk:dGHsemimetric_onM}, $d_{\mathrm{GH}}$ is a metric on $\M^{\pm}_{g,p}$, as proved below. The same argument shows that $d_{\mathrm{GH}}$ is also a metric on $\G_{g,p}$.
		\begin{proposition}
			$(\M^{\pm}_{g,p},d_{\mathrm{GH}})$ is a metric space for every $(g,p)$.
			\label{prop:M_g_n_metric_space}
		\end{proposition}
		\begin{proof}
			It suffices to show that $d_{\mathrm{GH}}$ distinguishes hyperbolic surfaces in $\M_{g,p}$. Given $\sigma,\tau\in\M^{\pm}_{g,p}$ with $d_{\mathrm{GH}}(\sigma,\tau)=0$, there exists a sequence of correspondences $\R_m\subset \sigma\times \tau$ with $\dis(\R_m)\le 1/m$, yielding
			$1/m$-isometries $f_m:\sigma\to \tau$ and $g_m:\tau\to \sigma$. We aim to construct an isometry by taking the limit of a subsequence of $\{f_{m}\}$.
			
			\noindent \textbf{Step 1.} \textbf{$\{f_m\}$ is pointwise bounded.} It suffices to consider the case that $S$ has punctures. Suppose that $\{f_m(z_0)\}$ is an escaping sequence for some $z_0\in \sigma$. By passing to subsequences, assume that $\{f_m(z_0)\}$ goes to a puncture $q$ (see Fig.~\ref{fig:GH_is_metric}). 
			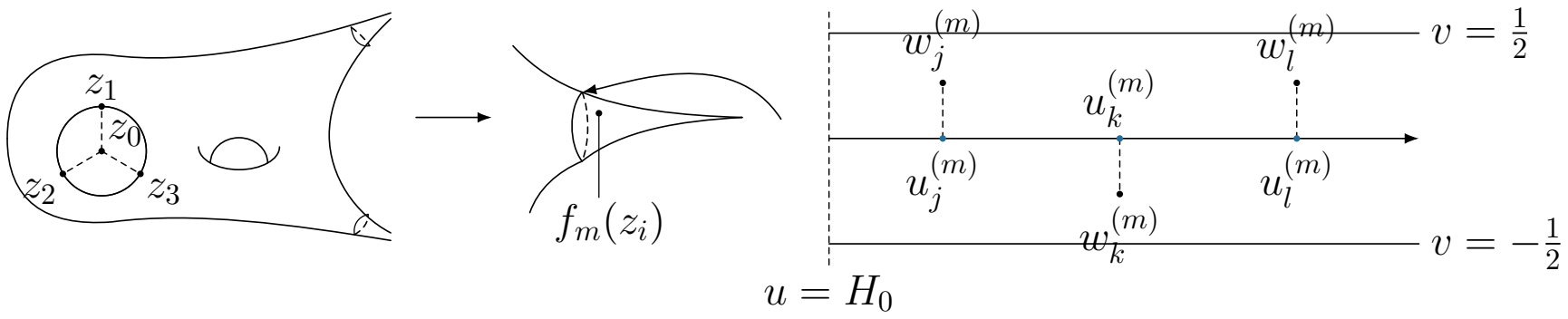
\begin{figure}[htbp]
				\centering
				
				\resizebox{0.9\linewidth}{!}{%
					\begin{tikzpicture}[
						line cap=round,
						line join=round,
						surface/.style={
							draw=black,
							line width=0.5pt
						},
						curve/.style={
							draw=black,
							line width=0.5pt
						},
						hidden/.style={
							draw=black,
							line width=0.5pt,
							dashed,
							dash pattern=on 2.2pt off 1.8pt
						},
						guide/.style={
							draw=black,
							line width=0.45pt,
							dashed,
							dash pattern=on 2pt off 1.8pt
						},
						arrow/.style={
							-{Latex[length=1.7mm]},
							draw=black,
							line width=0.5pt
						},
						dot/.style={
							circle,
							fill=black,
							inner sep=0pt,
							minimum size=2.2pt
						},
						bluedot/.style={
							circle,
							fill=myblue,
							inner sep=0pt,
							minimum size=2.2pt
						},
						lab/.style={
							font=\large,
							inner sep=1pt
						}
						]
						
						%================================================
						% Left: surface and marked points
						%================================================
						
						%================================================
						% Left: surface and marked points
						%================================================
						
						\begin{scope}[shift={(0,0)}]
							
							% Outer boundary
							\draw[surface]
							(0,0)
							.. controls (0,0.72) and (0.43,1.05) ..
							(1.22,0.99)
							.. controls (2.12,0.87) and (3.30,1.08) ..
							(4.55,1.49);
							
							\draw[surface]
							(0,0)
							.. controls (0,-0.74) and (0.45,-1.05) ..
							(1.24,-0.99)
							.. controls (2.22,-0.86) and (3.38,-1.02) ..
							(4.55,-1.21);
							
							% Right opening
							\draw[surface]
							(4.55,1.42)
							.. controls (4.10,1.00) and (3.82,0.50) ..
							(3.82,0.04)
							.. controls (3.82,-0.45) and (4.13,-0.90) ..
							(4.55,-1.12);
							
							% Upper hidden arc
							\draw[thin]
							(4.08,1.32)
							.. controls (4.10,1.17) and (4.18,1.08) ..
							(4.30,1.1);
							
							\draw[hidden]
							(4.08,1.32)
							.. controls (4.19,1.24) and (4.27,1.15) ..
							(4.30,1.1);
							
							% Lower hidden arc
							\draw[thin]
							(4.12,-1.14)
							.. controls (4.10,-1.03) and (4.16,-0.93) ..
							(4.28,-0.9);
							
							\draw[hidden]
							(4.12,-1.14)
							.. controls (4.23,-1.08) and (4.29,-0.98) ..
							(4.28,-0.9);
							
							% Handle opening
							\draw[surface]
							(2.27,-0.10)
							arc[
							start angle=180,
							end angle=360,
							x radius=0.48,
							y radius=0.27
							];
							
							\draw[surface]
							(2.4106,-0.2909)
							arc[
							start angle=180,
							end angle=0,
							x radius=0.3394,
							y radius=0.30
							];
							
							% Blue neighborhood
							\draw
							(1.12,-0.15) circle (0.53);
							
							\draw[surface]
							(1.12,-0.15) circle (0.53);
							
							% Marked points
							\coordinate (z0) at (1.12,-0.15);
							\coordinate (z1) at (1.12,0.38);
							\coordinate (z2) at (0.66,-0.42);
							\coordinate (z3) at (1.58,-0.42);
							
							% Radial segments
							\draw[guide] (z0)--(z1);
							\draw[guide] (z0)--(z2);
							\draw[guide] (z0)--(z3);
							
							% Points
							\node[dot] at (z0) {};
							\node[dot] at (z1) {};
							\node[dot] at (z2) {};
							\node[dot] at (z3) {};
							
							% Labels
							\node[lab,above=1pt] at (z1) {$z_1$};
							\node[lab,below left=1pt] at (z2) {$z_2$};
							\node[lab,below right=1pt] at (z3) {$z_3$};
							\node[lab,above right=1pt] at (z0) {$z_0$};
							
						\end{scope}
						
						%================================================
						% Arrow
						%================================================
						
						\draw[arrow] (4.85,0.25)--(5.75,0.25);
						
						%================================================
						% Middle: local picture
						%================================================
						
						\begin{scope}[shift={(6.00,0)}]
							
							% Shared endpoints on the two boundaries
							\coordinate (midtop) at (0.82,0.55);
							\coordinate (midbottom) at (0.82,-0.27);
							
							% Upper boundary
							\draw[curve]
							(0,1.10)
							.. controls (0.25,0.83) and (0.54,0.65) ..
							(midtop)
							.. controls (1.30,0.35) and (1.98,0.27) ..
							(2.72,0.25);
							
							% Lower boundary
							\draw[curve]
							(0.20,-0.88)
							.. controls (0.30,-0.60) and (0.52,-0.40) ..
							(midbottom)
							.. controls (1.28,0.10) and (1.98,0.21) ..
							(2.72,0.25);
							
							\draw[{Latex[length=1.7mm]}-,line width=0.5pt]
							(midtop)
							.. controls (1.36,0.66) and (2.61,1.12) ..
							(3.18,0.23);

							% Front part of the closed curve
							\draw[curve]
							(midtop)
							.. controls (0.66,0.36) and (0.66,-0.06) ..
							(midbottom);
							
							% Back part of the closed curve
							\draw[hidden]
							(midtop)
							.. controls (0.91,0.34) and (0.91,-0.06) ..
							(midbottom);
							
							% Image point
							\coordinate (imagepoint) at (1.02,0.30);
							\node[dot] at (imagepoint) {};
							
							% Label and leader
							\node[lab] at (1.15,-1.0) {$f_m(z_i)$};
							
							\draw (1.02,-0.7)--(1.02,0.30);
							
						\end{scope}
						
						%================================================
						% Right: strip coordinates
						%================================================
						
						\begin{scope}[shift={(9.75,0)}]
							
							% Vertical boundary u = H_0
							\draw[guide] (0,-1.50)--(0,1.50);
							
							% Horizontal boundaries
							\draw[curve] (0,1.25)--(7.00,1.25);
							\draw[curve] (0,-1.25)--(7.00,-1.25);
							
							% Real axis
							\draw[arrow] (0,0)--(7.00,0);
							
							% Strip labels
							\node[lab,anchor=west] at (7.10,1.25)
							{$v=\frac12$};
							
							\node[lab,anchor=west] at (7.10,-1.25)
							{$v=-\frac12$};
							
							\node[lab,anchor=north] at (0,-1.58)
							{$u=H_0$};
							
							% Points on the real axis
							\coordinate (uj) at (1.35,0);
							\coordinate (uk) at (3.45,0);
							\coordinate (ul) at (5.55,0);
							
							% Points away from the real axis
							\coordinate (wj) at (1.35,0.66);
							\coordinate (wk) at (3.45,-0.66);
							\coordinate (wl) at (5.55,0.66);
							
							% Vertical guides
							\draw[guide] (uj)--(wj);
							\draw[guide] (uk)--(wk);
							\draw[guide] (ul)--(wl);
							
							% Axis points
							\node[bluedot] at (uj) {};
							\node[bluedot] at (uk) {};
							\node[bluedot] at (ul) {};
							
							% Points off the axis
							\node[dot] at (wj) {};
							\node[dot] at (wk) {};
							\node[dot] at (wl) {};
							
							% Labels of axis points
							\node[lab,anchor=north] at (1.35,-0.10)
							{$u_j^{(m)}$};
							
							\node[lab,anchor=south] at (3.45,0.10)
							{$u_k^{(m)}$};
							
							\node[lab,anchor=north] at (5.55,-0.10)
							{$u_l^{(m)}$};
							
							% Labels of points off the axis
							\node[lab,anchor=south] at (1.35,0.76)
							{$w_j^{(m)}$};
							
							\node[lab,anchor=north] at (3.45,-0.76)
							{$w_k^{(m)}$};
							
							\node[lab,anchor=south] at (5.55,0.76)
							{$w_l^{(m)}$};
							
						\end{scope}
						
					\end{tikzpicture}%
				}
				
				\caption{$\{f_{m}(z_i)\}$ escapes into a cusp.}
				\label{fig:GH_is_metric}
			\end{figure}

			Let $\epsilon$ be the injectivity radius of $\sigma$. Fix distinct points $z_1,z_2$ and $z_3$ on $\partial B(z_0,\epsilon /2)$ with pairwise distance $\rho$ and set $w_i^{(m)}=f_{m}(z_{i}^{(m)})$. Then
			\begin{equation}
				|d(w_j^{(m)},w_k^{(m)})-\rho|\le 1/m,
				\label{equ:dis_zi_zj}
			\end{equation}
			for $j\neq k$. We identify the cusp neighborhood $\C_{\tau}(q)$ with 
			\[
			\{z\in \mathbb{C}:\Re z>1/2\}/\left\langle z\mapsto z+i\right\rangle.
			\]
			Let $H_0\in (\max(5/\rho,1/2),\infty)$ be sufficiently large such that
			\[
			\C_{\tau}(q)^{H_0}\overset{\Delta}{=}\{z\in \mathbb{C}:\Re z>H_0\}/\left\langle z\mapsto z+i\right\rangle
			\subset \C_{\tau}(q)
			\]
			is isometrically embedded into $\tau$ as a metric space. Choose $N\in (5/\rho,\infty)$ such that for every $m>N$, each $w_k^{(m)}$ lies in $\C_{\tau}(q)^{H_0}$.
			
			Since $\C_{\tau}(q)^{H_0}$ is almost isometric to the ray $[H_0,\infty)\subset \C_{\tau}(q)^{H_0}$, it cannot contain three almost equidistant points. To see this, let $u_k^{(m)}+iv_k^{(m)}$ be the coordinates of $w_k^{(m)}$. For $m>N$, applying (\ref{equ:dis_zi_zj}) yields
			\begin{equation}
				d(u_j^{(m)},u_k^{(m)})\le d(w_j^{(m)},w_k^{(m)})\le \rho+\frac{1}{m}\le \rho+\frac{1}{N},
				\label{equ:vj_vk_le}
			\end{equation}
			and 
			\begin{equation}
				d(u_j^{(m)},u_k^{(m)})\ge d(w_j^{(m)},w_k^{(m)})-1/H_0\ge \rho-\frac{1}{N}-1/H_0,
				\label{equ:vj_vk_ge}
			\end{equation}
			for $j\neq k$. By passing to subsequences, assume $v_1^{(m)}\le v_2^{(m)}$ and $v_1^{(m)}\le v_3^{(m)}$ for all $m>N$. Then putting (\ref{equ:vj_vk_le}) and (\ref{equ:vj_vk_ge}) together yields
			\[
			d(u_2^{(m)},u_3^{(m)})= |d(u_1^{(m)},u_3^{(m)})-d(u_1^{(m)},u_2^{(m)})|\le 2/N+1/H_0.
			\]
			Combined with $N>{5}/{\rho}$ and $H_0>{5}/{\rho}$, 
			this contradicts the inequality
			\[
			d(u_2^{(m)},u_3^{(m)})\ge \rho-1/N-1/H_0>2/N+1/H_0.
			\]
			Therefore, $\{f_m(z)\}$ is bounded for every $z\in \sigma$.
			
			\noindent \textbf{Step 2.} \textbf{The limit map is an isometry.} The remaining proof is standard. Let $\mathcal{D}$ denote a countable dense subset of $\sigma$. By diagonal argument, without loss of generality, we may assume that $\{f_m|_{\mathcal{D}}\}$ converges to a limit map $f:\mathcal{D}\to \tau$. Hence
			\begin{equation}
				|d(f(s_1),f(s_2))-d(s_1,s_2)|\le \sup_{m\ge k}\dis(f_m)\le 1/k \xrightarrow{k\to \infty} 0
			\end{equation}
			for any $s_1,s_2\in \mathcal{D}$, i.e. $f$ is an isometric embedding from $\mathcal{D}$ into $\tau$.
			
			Since $\sigma$ is the completion of $\mathcal{D}$, $f$ uniquely extends to an isometric embedding from $\sigma$ to $\tau$ and similarly the limit map of (a subsequence of) $\{g_m\}$ extends to an isometric embedding $g:\tau\to \sigma$. As $(g_m(w'),w')\in \R_{m}$ and $(g_m(w'),f_mg_m(w'))\in \R_{m}$ for any $w'\in \tau$, we have
			\[
			|d(f_m\c g_m(w'),w')|\le \dis(\R_{m})\le  1/m\xrightarrow{m\to \infty} 0.
			\]
			Combining this with $f_m\c g_{m}\to f\c g$ yields $f\c g (w')=w'$, i.e. $f\c g=\id$, which shows that $f$ is surjective and thus an isometry.
		\end{proof}
		
		\subsection{Proof of Theorem \ref{thm:dgh_le_dl}} We prove Theorem \ref{thm:dgh_le_dl} via the graph model.
		\begin{lemma}
			\label{lem:w_l_log_l_bounded addtive_error}
			Fix $L_0>0$.
			The function $w(\ell)=\arcsinh(\frac{1}{\sinh(\ell/2)})$ is strictly decreasing on $(0,\infty)$ and
			\begin{equation}
				0\le w(\ell)-w(\ell')\le \log(1/\ell)-\log (1/{\ell'})
				\label{equ:collar_1_Lip_le}
			\end{equation}
			for all $\ell'\ge \ell>0$. Moreover, there is a constant $C$ depending only on $L_0$ such that for every $\ell\in (0,L_0]$,
			\begin{equation}
				\label{equ:additive_ineq_collar_function}
				|w(\ell)-\log(1/\ell)|\le C.
			\end{equation}
		\end{lemma}
		\begin{proof}
			Set $x=\frac{1}{\sinh (\ell/2)}$. Then for $\ell\in (0,L_0]$, we have
			\begin{equation}
				w(\ell)=\log x +\log \left( 1+\sqrt{1+{1}/{x^2}}\right) \le  
				\log (1/\ell)
				+\cosh(\frac{L_0}{2})
				+\log 2.
				\label{equ:collar_le_log_1_over_ell}
			\end{equation}
			Choose a number $C_1>0$ such that $\sinh({\ell}/{2})\le C_1 \ell $ on $[0,L_0]$. Then
			\[
			w(\ell)\ge \log x +\log 2 \ge \log (1/\ell)+\log (1/C_{1})+\log 2,
			\]
			which together with (\ref{equ:collar_le_log_1_over_ell}) yields (\ref{equ:additive_ineq_collar_function}).
			
			Integrating $\frac{dw}{-d\log \ell}=\frac{\ell/2}{\sinh(\ell/2)}<1$ over $[\log \ell,\log\ell']$ gives (\ref{equ:collar_1_Lip_le}).
		\end{proof}
		
		\begin{definition}
			Two graphs are \textit{combinatorially equivalent} if they are up to a graph isomorphism. Moreover, two multicurves on $S$ are \textit{topologically equivalent} if they lie in the same $\Mod_{g,p}$-orbit.
		\end{definition}
		
		\begin{proof}[Proof of Theorem \ref{thm:dgh_le_dl}]
			Given $\sigma,\tau\in \T_{g,p}$, let $\Gamma=\{[\alpha_{i}]\}$ and $\Gamma'=\{[\alpha'_{i}]\}$ be shortest pants decompositions on $\sigma$ and $\tau$, respectively. Denote by $G$ and $H$ the metric graphs dual to $\Gamma$ and $\Gamma'$, respectively. Set $\ell_{i}=\ell_{\sigma}(\alpha_i)$, $\ell'_{i}=\ell_{\tau}(\alpha_{i}')$ and let $e_i,e_i'$ be the dual edge to $\alpha_i$ and $\alpha_i'$, respectively. By Lemma \ref{lem:cor_thickthin_decom}, it suffices to bound $d_{\mathrm{GH}}(G,H)$ from above.
			
			First suppose $\Gamma=\Gamma'$, i.e. $\alpha_i\simeq\alpha_i'$ for all $i$. Let $f$ be the graph isomorphism $f:G\to H$ sending $e_i$ to $e_i'$ linearly. Since 
			\begin{equation}
				|\ell_{e_i}-\ell_{e_i'}|=2|w(\ell_i)-w(\ell_i')|
				\le 2 \left|\log(\ell_i)-\log(\ell_{i}')\right|\le 
				2 d_{\mathrm{L}}(\sigma,\tau)
				\label{equ:first_compute_edge_len_diff_le_dL}
			\end{equation}
			and each of $G,H$ has $(3g-3+p)$ bounded edges, we have
			\begin{equation}
				d_{\mathrm{GH}}(G,H)\le \frac{1}{2}\dis(f) \le (3g-3+p)d_{\mathrm{L}}(\sigma,\tau).
				\label{equ:GH_le_dL_common_pants}
			\end{equation}
			
			Next assume $\Gamma\neq \Gamma'$ and write $k=|\Gamma'\setminus\Gamma|$. For $[\alpha_i']\in \Gamma'\setminus\Gamma$, pick $[\alpha] \in \Gamma$ intersecting $\alpha_i'$. Then  $\ell_{\sigma}(\alpha_i')> 2w(\ell_{\sigma}(\alpha))\ge 2 \epsilon_0$ (see Fact \ref{fact:Bers_const}), and hence $w(\ell_{\sigma}(\alpha_i'))\le w (2\epsilon_0)$. Combining this with (\ref{equ:first_compute_edge_len_diff_le_dL}) yields
			\begin{equation}
				\label{equ:ell_not_common_pants_le_2dL}
				\ell_{e_i'}=2w(\ell_{i}')\le 2d_{\mathrm{L}}(\sigma,\tau)+D_1,
			\end{equation}
			where $D_1\overset{\Delta}{=}2w(2\epsilon_0)$. The same bound holds for  $\ell_{e_i}$ with $[\alpha_i]\in \Gamma\setminus\Gamma'$.
			
			Collapse $G$ along $\{e_{i}:\alpha_i\in \Gamma\setminus \Gamma' \}$ and $H$ along $\{e_{j}':\alpha_{j}'\in \Gamma'\setminus \Gamma\}$. The resulting collapsed graphs $G'$ and $H'$ are exactly the dual graphs of $\Gamma\cap \Gamma'$ with respect to $\sigma$ and $\tau$, respectively (see Fig.~\ref{fig:surface_GH_le_dL}).
			
			Since at most $k$ edges are collapsed in each graph, it follows from (\ref{equ:ell_not_common_pants_le_2dL}) that
			\begin{equation}
				d_{\mathrm{GH}}(G,H)\le d_{\mathrm{GH}}(G',H')+2k(2d_{\mathrm{L}}(\sigma,\tau)+D_1).
				\label{equ:GH_le_dL_case2}
			\end{equation}
			Analogous to (\ref{equ:GH_le_dL_common_pants}), $d_{\mathrm{GH}}(G',H')$ is bounded above by  $(3g-3+p-k)d_{\mathrm{L}}(\sigma,\tau)$. Substituting this into (\ref{equ:GH_le_dL_case2}) yields
			\[
			d_{\mathrm{GH}}(G,H)\le (12g-12+4p)d_{\mathrm{L}}(\sigma,\tau)+(6g-6+2p)D_1.
			\]
			Together with (\ref{equ:GH_le_dL_common_pants}) and the $\Mod_{g,p}$-action, this completes the proof.
		\end{proof}
		
		\subsection{Failure of quasi-isometry} 
\begin{figure}[htbp]
			\centering
			
			%================================================
			% (a)
			%================================================
			\begin{subfigure}[t]{0.7\linewidth}
				\centering
				
				\resizebox{\linewidth}{!}{%
					\begin{tikzpicture}[
						line cap=round,
						line join=round,
						surface/.style={
							draw=black,
							line width=0.5pt
						},
						curve/.style={
							draw=black,
							line width=0.5pt
						},
						hidden/.style={
							draw=black,
							line width=0.5pt,
							dashed,
							dash pattern=on 2.4pt off 1.8pt
						},
						graphline/.style={
							draw=black,
							line width=0.5pt
						},
						vertex/.style={
							circle,
							fill=black,
							inner sep=0pt,
							minimum size=2.5pt
						},
						redvertex/.style={
							circle,
							fill=red,
							inner sep=0pt,
							minimum size=3.5pt
						},
						lab/.style={
							font=\large,
							inner sep=1pt
						}
						]
						
						%--------------------------------------------
						% Surface
						%--------------------------------------------
						
						% Upper outer contour
						\draw[surface]
						(0,0)
						.. controls (0,0.55) and (0.24,0.83) ..
						(0.72,0.80)
						.. controls (1.85,0.74) and (3.30,0.90) ..
						(4.35,1.08);
						
						% Lower outer contour
						\draw[surface]
						(0,0)
						.. controls (0,-0.56) and (0.28,-0.86) ..
						(0.78,-0.83)
						.. controls (1.90,-0.72) and (3.35,-0.89) ..
						(4.35,-0.99);
						
						% Inner right contour
						\draw[surface]
						(4.35,1.00)
						.. controls (3.85,0.73) and (3.58,0.34) ..
						(3.58,-0.02)
						.. controls (3.58,-0.39) and (3.87,-0.70) ..
						(4.35,-0.87);
						
						% Small holes
						\draw[surface] (0.72,0.01) ellipse (0.20 and 0.14);
						\draw[surface] (3.09,0.03) ellipse (0.20 and 0.14);
						
						% Central oval
						\draw[surface,rotate around={12:(1.95,0.02)}]
						(1.95,0.02) ellipse (0.35 and 0.19);
						
						% Upper part of the central curve
						\draw[curve]
						(1.94,0.80)
						.. controls (1.80,0.70) and (1.80,0.43) ..
						(1.91,0.22);
						
						\draw[hidden]
						(1.94,0.80)
						.. controls (2.09,0.67) and (2.10,0.43) ..
						(2.01,0.21);
						
						% Lower part of the central curve
						\draw[curve]
						(1.96,-0.17)
						.. controls (1.83,-0.38) and (1.85,-0.65) ..
						(2.05,-0.78);
						
						\draw[hidden]
						(1.96,-0.17)
						.. controls (2.12,-0.38) and (2.15,-0.64) ..
						(2.05,-0.78);
						
						% Small hidden arc near the upper-right end
						\draw[curve]
						(3.76,0.99)
						.. controls (3.75,0.86) and (3.81,0.75) ..
						(3.92,0.68);
						
						\draw[hidden]
						(3.76,0.99)
						.. controls (3.88,0.90) and (3.93,0.80) ..
						(3.92,0.68);
						
						% Labels and continuation marks
						\node[lab] at (1.60,0.38) {$\alpha_1$};
						\node[lab] at (1.62,-0.43) {$\alpha_2$};
						
						\node[lab] at (2.55,0.12) {$\cdots$};
						\node[lab,rotate=-18] at (3.80,-0.72) {$\cdots$};
						
						%--------------------------------------------
						% Dual graph
						%--------------------------------------------
						
						\begin{scope}[shift={(7.40,0)}]
							
							% Loop
							\draw[graphline] (0,0) circle (0.70);
							
							% Marked vertices
							\node[redvertex] at (135:0.70) {};
							\node[vertex] at (0.70,0) {};
							
							% Infinite edges
							\draw[graphline] (0.70,0)--(1.85,0.90);
							\draw[graphline] (0.70,0)--(2.02,-0.80);
							
							% Labels
							\node[lab] at (0.12,0.92) {$e_1$};
							\node[lab] at (-0.43,-0.88) {$e_2$};
							
							\node[lab] at (2.14,0.98) {$\infty$};
							\node[lab] at (2.30,-0.84) {$\infty$};
							\node[lab,rotate=-25] at (1.78,-0.06) {$\cdots$};
							
						\end{scope}
						
					\end{tikzpicture}%
				}
				
				\caption{}
				\label{fig:counter_eg2}
			\end{subfigure}
			
			\par\vspace{1em}
			
			%================================================
			% (b)
			%================================================
			\begin{subfigure}[t]{0.7\linewidth}
				\centering
				
				\resizebox{\linewidth}{!}{%
					\begin{tikzpicture}[
						line cap=round,
						line join=round,
						surface/.style={
							draw=black,
							line width=0.5pt
						},
						curve/.style={
							draw=black,
							line width=0.5pt
						},
						hidden/.style={
							draw=black,
							line width=0.5pt,
							dashed,
							dash pattern=on 2.4pt off 1.8pt
						},
						graphline/.style={
							draw=black,
							line width=0.5pt
						},
						vertex/.style={
							circle,
							fill=black,
							inner sep=0pt,
							minimum size=2.5pt
						},
						redvertex/.style={
							circle,
							fill=red,
							inner sep=0pt,
							minimum size=3.5pt
						},
						lab/.style={
							font=\large,
							inner sep=1pt
						}
						]
						
						%--------------------------------------------
						% Surface
						%--------------------------------------------
						
						% Upper outer contour
						\draw[surface]
						(0,0)
						.. controls (0,0.58) and (0.25,0.83) ..
						(0.73,0.80)
						.. controls (1.86,0.75) and (3.27,0.91) ..
						(4.16,1.17);
						
						% Lower outer contour
						\draw[surface]
						(0,0)
						.. controls (0,-0.58) and (0.24,-0.91) ..
						(0.74,-0.84)
						.. controls (1.92,-0.62) and (3.25,-0.86) ..
						(4.38,-1.06);
						
						% Interior hole
						\draw[surface] (1.34,0.03) ellipse (0.37 and 0.20);
						
						% Upper right opening
						\draw[surface]
						(4.16,1.02)
						.. controls (3.72,0.79) and (3.40,0.46) ..
						(3.40,0.24)
						.. controls (3.40,0.05) and (3.72,-0.01) ..
						(4.32,0.02);
						
						% Lower right opening
						\draw[surface]
						(4.32,-0.10)
						.. controls (3.80,-0.10) and (3.60,-0.22) ..
						(3.62,-0.37)
						.. controls (3.65,-0.56) and (3.97,-0.76) ..
						(4.38,-0.90);
						
						% alpha_1
						\draw[curve]
						(3.40,0.24)
						.. controls (3.18,0.05) and (3.02,-0.37) ..
						(3.10,-0.77);
						
						\draw[hidden]
						(3.40,0.24)
						.. controls (3.47,-0.08) and (3.34,-0.52) ..
						(3.10,-0.77);
						
						% Small hidden arc near the upper end
						\draw[curve]
						(3.87,1.09)
						.. controls (3.86,1.00) and (3.90,0.91) ..
						(3.98,0.87);
						
						\draw[hidden]
						(3.87,1.09)
						.. controls (3.98,1.04) and (4.02,0.96) ..
						(3.98,0.87);
						
						\node[lab] at (2.72,-0.12) {$\alpha_1$};
						
						%--------------------------------------------
						% Dual graph
						%--------------------------------------------
						
						\begin{scope}[shift={(7.40,0)}]
							
							% Horizontal edge
							\draw[graphline] (-1.20,0)--(1.05,0);
							
							% Infinite edges
							\draw[graphline] (1.05,0)--(1.82,0.66);
							\draw[graphline] (1.05,0)--(1.80,-0.88);
							
							% Vertices
							\node[redvertex] at (-0.08,0) {};
							\node[vertex] at (1.05,0) {};
							
							% Labels
							\node[lab] at (0.53,-0.31) {$e_1$};
							
							\node[lab] at (-1.47,0.04) {$\infty$};
							\node[lab] at (2.08,0.72) {$\infty$};
							\node[lab] at (2.08,-0.99) {$\infty$};
							\node[lab,rotate=-55] at (1.68,-0.17) {$\cdots$};
							
						\end{scope}
						
					\end{tikzpicture}%
				}
				
				\caption{}
				\label{fig:counter_eg3}
			\end{subfigure}
			
			\caption{%
				(a) For $g\ge 3$, $p\ge 0$ or $g\ge 2$, $p\ge 1$,
				the graphs $\Psi(\sigma_k),\Psi(\tau_k)$ collapse
				onto the wedge of the $p$-legged star and a circle with
				perimeter $8\log k$.
				(b) For $g=1$, $p\ge 3$, they collapse onto the
				$p$-legged star. The valence-two vertices are marked in red.%
			}
			\label{fig:counter_examples}
		\end{figure}
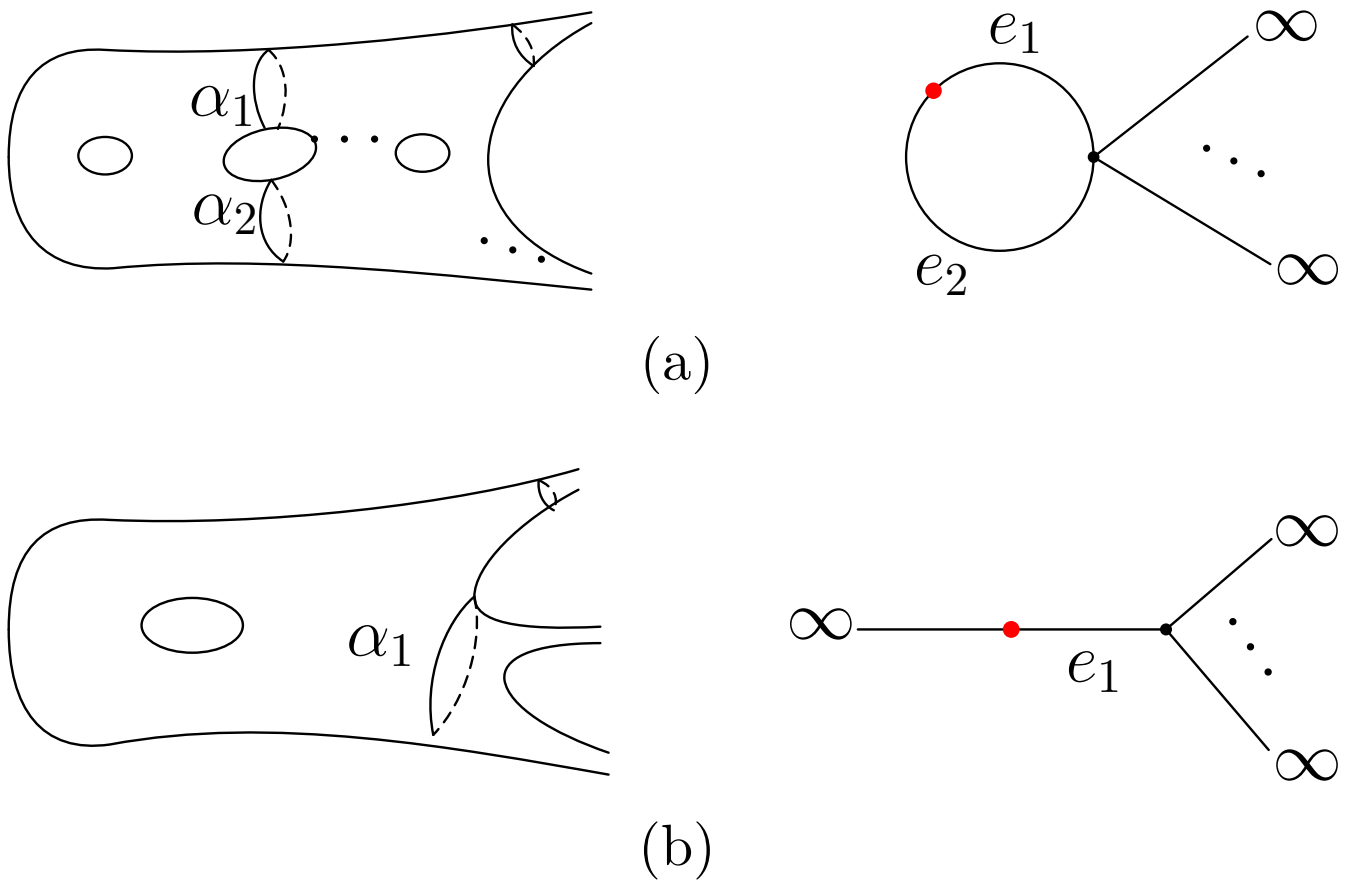

Given Theorem \ref{thm:dgh_le_dl}, it is natural to wonder whether the two metrics might be quasi-isometric. Note that the dual graphs of some multicurves contain vertices of valence two as in Fig.~\ref{fig:counter_examples}. Hence, several curves may be compared as a whole, without distinguishing their individual contributions to \GH distance. For most moduli spaces, based on this observation and graph models, we finally construct surfaces $\{\sigma_{k}\},\{\tau_{k}\}$ such that $d_{\mathrm{L}}(\sigma_{k},\tau_{k})\to \infty$, whereas $d_{\mathrm{GH}}(\Psi(\sigma_{k}),\Psi(\tau_{k}))=O(1)$, i.e. uniformly bounded. 
		
		\begin{proof}[Proof of Proposition \ref{prop:quasi_isometry_wrong}]
			By above analysis and $d_{\mathrm{L}}\le 2d_{\mathrm{T}}$, it suffices to show that $d_{\mathrm{GH}}$ is not quasi-isometric to $d_{\mathrm{L}}$. We distinguish two cases. 
			
			\noindent \textbf{Case 1.} $g\ge 3,p\ge 0$, or $g\ge 2,p\ge 1$. Let $\alpha_1$ and $\alpha_2$ be homologous non-separating curves as in Fig.~\ref{fig:counter_eg2}. Extend them to a pants decomposition $\Gamma=\{[\alpha_i]\}$ together with seam curves. Define $\sigma_{k},\tau_{k}\in \M_{g,p}$ such that they have lifts in $\T_{g,p}$ with the Fenchel-Nielsen coordinates
			\[
			\biggl(\frac{1} {k^2},0\biggr)^{2}\times (1,0)^{3g-5+p},\qquad
			\biggl(\frac{1}{k},0\biggr)\times \biggl(\frac{1}{k^{3}},0\biggr)\times (1,0)^{3g-5+p},
			\]
			respectively, with respect to the coordinate system of curves. On each of them, by Remark \ref{rmk:Gammauiniqueshortest}, $\Gamma$ is the unique shortest pants decomposition and $\alpha_2$ is homotopic to a systole. By (\ref{equ:sysbound}), we obtain
			\[
			d_{\mathrm{L}}(\sigma_k,\tau_k)\ge \bigg|\log\frac{\sys(\tau_k)}{\sys(\sigma_k)}\bigg|=\log k\to \infty.
			\]
			
			In contrast, each of $\Psi(\sigma_{k}),\Psi(\tau_{k})$ collapses onto the dual graph of $\{\alpha_1,\alpha_2\}$ along all edges not dual to $\alpha_1$ and $ \alpha_2$, which by Lemma \ref{lem:w_l_log_l_bounded addtive_error} is uniformly close to a circle with perimeter $8\log k$ with $p$ legs attached, as in Fig.~\ref{fig:counter_eg2}. Applying Lemma \ref{lem:cor_thickthin_decom} yields $d_{\mathrm{GH}}(\sigma_{k},\tau_{k})=O(1)$.
			
			\noindent \textbf{Case 2.} $g=1$ and $p\ge 3$. Let $\alpha_1$ be a separating curve bounding a once-punctured torus as in Fig.~\ref{fig:counter_eg3} and  extend it to a pants decomposition $\{[\alpha_i]\}$. Pick $\{\sigma_{k}\}_{k\ge 1}$ with $\ell_{\sigma_{k}}(\alpha_1)=1/k$ and $\ell_{\sigma_{k}}(\alpha_i)=1$ for all $i\neq 1$. By Lemma \ref{lem:cor_thickthin_decom}, $\sigma_{k}$ is uniformly close to the $p$-legged star, so $d_{\mathrm{GH}}(\sigma_k,\sigma_1)=O(1)$ while $d_{\mathrm{L}}(\sigma_k,\sigma_1)\ge |\log\frac{\sys(\sigma_{k})}{\sys(\sigma_1)}|=\log k\to  \infty$.
		\end{proof}
		
		\begin{figure}[h]
			\centering
			\includegraphics[width=0.6\linewidth]{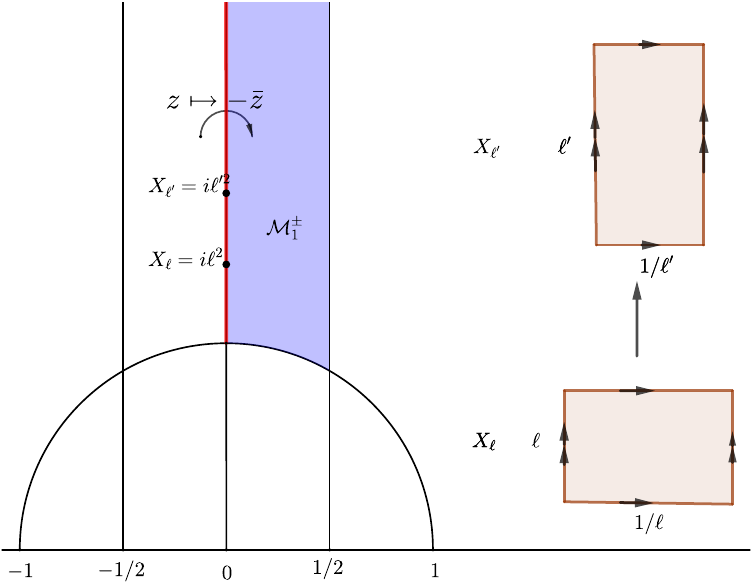}
			\caption{$\M_{1}=\mathbb{H}/\mathrm{SL}_{2}(\Z)$ and $\M^{\pm}_{1}=\mathbb{H}/\text{GL}_{2}(\Z)$.}
			\label{fig:genus_1_moduli_space}
		\end{figure}
		
		\begin{remark}
			The moduli space $\M_{1}$ of flat tori (see Fig.~\ref{fig:genus_1_moduli_space}) is almost-isometric to the ray $\{X_{\ell}\}_{\ell\ge 1}$ with respect to $d_{\mathrm{L}}$, where $X_\ell$ is the flat torus obtained from a rectangle with side lengths $\ell$ and $1/\ell$. For $\ell<\ell'$, the length-spectrum distance between $X_{\ell}$ and $X_{\ell'}$ is $\log ({\ell'}/{\ell})$, while $d_{\mathrm{GH}}(X_{\ell},X_{\ell'})\in [\frac{\ell'-\ell-1}{4},\frac{\ell'-\ell+1}{4}]$ by an elementary estimate. Thus $\id:(\M_{1},d_{\mathrm{GH}})\to (\M_{1},d_{\mathrm{L}})$ is not a quasi-isometry.
		\end{remark}
		
		\section{Quasi-isometry criterion on $\M_{g,p}$}
		\label{sec:large_scale_genus_2}
		Our goal is to establish a quasi-isometry criterion for the metrics in Theorem \ref{thm:dL_le_dGH}. By previous results, it remains to show that $d_{\mathrm{T}}$ is coarsely bounded by $d_{\mathrm{GH}}$. We focus on estimating the \GH distance between graphs and then translate the estimate back to surfaces.
		
		Lemma \ref{lem:preserve_combinatorial_type} together with Lemma \ref{lem:dcone_le_dGH} yields a lower bound for \GH distance between graphs satisfying the required conditions, whose proof is simple but tedious. Lemmas \ref{lem:collapse_T} and \ref{lem:relax_short_edges_cond} deal with the comparison for general graphs. Finally, we isolate all obstructions to quasi-isometry and formulate a quasi-isometry criterion (Theorem \ref{thm:quasi_isometry_criterion}).
		
		An edge is \textit{$L$-short} if its length is less than $L$. A vertex of valence at least three is called a \textit{branch point}.
		\begin{convention}
			\label{cvn:GH_finite}
			In this section, we always assume that graphs $G,H$ satisfy $d_{\mathrm{GH}}(G,H)=:\delta<\infty$.
		\end{convention}
		\subsection{Graphs without $L$-short edges} We first deal with graphs $G,H$ without $L$-short edges and valence-two vertices.
		
		\begin{lemma}[Combinatorial lemma]
			\label{lem:preserve_combinatorial_type}
			For any $\epsilon\in (0,1/100]$\footnote{The bound $1/100$ is not essential and $\epsilon=1/100$ suffices for our purposes. In fact, any sufficiently small $\epsilon$ works.}, if graphs $G$ and $H$ have no $L$-short edges with $L:=\delta/\epsilon<\infty$ and have no vertices of valence $two$, then they are combinatorially equivalent.
		\end{lemma}
		
		\begin{proof}
			If $\delta=0$, since $G,H$ have no valence-two vertices and any homeomorphism preserves local structure at every point, then each isometry between them induces a valence-preserving bijection between vertex sets, and hence it is a graph isomorphism. Suppose $\delta>0$ and let $f:G\to H$ and $g:H\to G$ be  $3\delta$-isometries induced by a correspondence $\R$ with $\dis(\R)<3\delta$. Roughly speaking, $f$ and $g$ are merely perturbations between $G$ and $H$, since $\delta$ is relatively small compared with the edge lengths. Our aim is to recover graph isomorphisms $h_0,h_1$ between $G$ and $H$ using $f,g$. In Step 1, we define $h_0(x)$ for $x\in V(G)$ as the (unique) nearest vertex of $H$ to $f(x)$. Since an edge $e$ has a unique midpoint $m$, it suffices to define $h_0(e)$ to be the unique edge containing $f(m)$, whose existence and uniqueness are shown in Step 2.
			
			\smallskip
			\noindent\textbf{Step 1.} \textbf{Vertex bijections.}
			Given $x\in V(G)$,
			we shall show that $h_0(x)$ lies in the $(\rho/3+3\delta)$-neighborhood of some vertex in $H$ with $\rho=L/3$, and so the nearest vertex is unique. Suppose that $x$ is of  valence $k\ge 3$. Pick distinct points $\{x_i\}_{i=1}^{k}$ in $G$ with $d(x_i,x)=\rho/3$. Then for $i\neq j$,
			\begin{equation}
				\label{equ:yij_constraint}
				\begin{aligned}
					\frac{2\rho}{3}-3\delta \le  d(f(x_i),f(x_j))
					&\le \frac{2\rho}{3}+3\delta,\\
					\frac{\rho}{3}-3\delta \le d(f(x_i),f(x))
					&\le \frac{\rho}{3}+3\delta.
				\end{aligned}
			\end{equation}
			
			Assume that $f(x)$ is not in the $({\rho}/{3}+3\delta)$-neighborhood of any vertex. Then (\ref{equ:yij_constraint}) implies that $f(x),f(x_i)$ all lie in the same edge or leg. We may assume that $f(x_1),f(x_2)$ lie on the same side of $f(x)$. Hence $d(f(x_1),f(x_2))\le 6\delta$ implies $\dis(f)\ge d(x_1,x_2)-d(f(x_1),f(x_2))>3\delta$, a contradiction. 
			Similarly, a vertex of valance one is mapped into the $(\rho/3+3\delta)$-neighborhood of a vertex of $H$ and we define $h_1:V(H)\to V(G)$ using $g$ in the same way.
			
			It remains to show $h_1\c h_0=\id$ on $V(G)$. Let $x\in V(G)$ and $y=h_0(x)$. Combining $	d(g\c f(x),x)\le \dis(\R)< 3\delta$ with
			\[
			d(g\c f(x),g(y))\le d(f(x),y)+3\delta\le \frac{\rho}{3}+6\delta,
			\]
			we obtain $	d(g(y),x)\le {\rho}/{3}+9\delta$, which forces $h_1(y)=x$; otherwise $\dis(g)\ge L-2\cdot({\rho}/{3}+9\delta)>3\delta$. Consequently, $h_1\c h_0=\id$ on $V(G)$ and similarly $h_0\c h_1=\id$ on $V(H)$.
			
			\smallskip
			\noindent\textbf{Step 2.} \textbf{Homomorphisms between the compact cores.} Let $e\in E(G)$ join vertices $x_1,x_2$ with midpoint $m$. To define $h_0(e)$, it suffices to check that there exists a unique edge containing $f(m)$ and joining $h_0(x_1),h_0(x_2)$. We distinguish two cases.
			
			\noindent \textbf{Case 1.} $e$ joins distinct vertices $x_1$ and $x_2$.
			Let $y_{i}=h_0(x_{i})$. If $f(m)$ is not contained in any edge joining $y_1$ and $y_2$, then there exists a geodesic from $f(m)$ to $y_1$ (or $y_2$) passing through a vertex $y_3\neq y_1$. Set $x_3=h_1(y_3)$. Therefore, we have
			\begin{equation}
				d(y_3,f(m))= d(y_1,f(m))-d(y_3,y_1)\le d(y_1,f(m))-L
				\label{equ:fm_y3}.
			\end{equation}
			Substituting 		$d(y_1,f(m))\le d(y_1,f(x_1))+d(f(x_1),f(m))$ into (\ref{equ:fm_y3}) yields  
			\[
			d(g(y_3),m)\le(\frac {\rho} {3} +3\delta)+d(x_1,m)-L+6\delta.
			\]
			Combined with $d(x_3,g(y_3))\le {\rho}/{3}+3\delta$,
			this yields
			\[
			d(x_3,m)\le d(g(y_3),x_3)+d(g(y_3),m)<d(x_1,m).
			\]	
			Hence, $e$ contains the vertex $x_3$ in the interior, which is a contradiction.
			
			\noindent \textbf{Case 2.} {$e$ is a loop at $x\in V(G)$.} If no loops at $y=h_0(x)$ contain $f(m)$, choose a geodesic $\eta$ from $f(m)$ to $y$. There are three possibilities: 
			\begin{enumerate}[(i)]
				\item  $\eta$ passes through another vertex $y'$ before reaching $y$,
				\item $\eta$ is contained in an edge $e'$ joining $y$ and $y''$ with $y''\neq y$,
				\item $\eta$ is contained in a leg at $y$.
			\end{enumerate}
			
			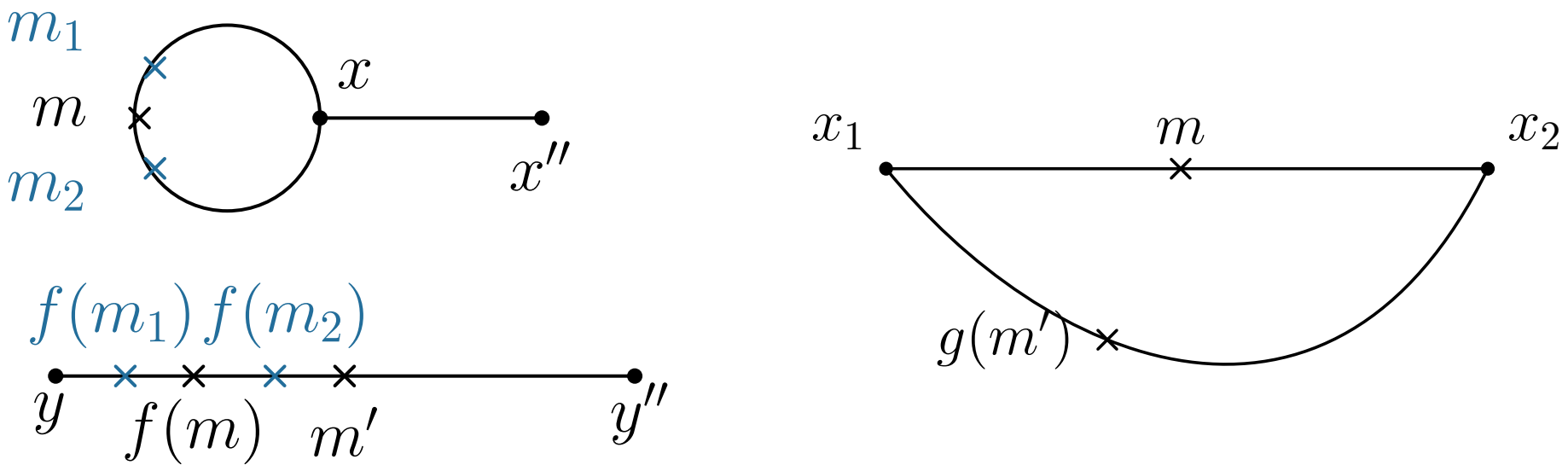
\begin{figure}[htbp]
				\centering
				
				%================================================
				% (a) Left subfigure
				%================================================
				\begin{subfigure}[t]{0.48\linewidth}
					\centering
					
					\parbox[c][4.2cm][c]{\linewidth}{%
						\centering
						\adjustbox{max width=\linewidth,max totalheight=4cm}{%
							\begin{tikzpicture}[
								line cap=round,
								line join=round,
								outline/.style={
									draw=black,
									line width=0.75pt
								},
								edge/.style={
									draw=black,
									line width=0.75pt
								},
								lab/.style={font=\large},
								blab/.style={
									font=\large,
									text=myblue
								}
								]
								
								% Circle and attached edge
								\draw[outline] (0,2) circle (0.72);
								
								\coordinate (mone) at (-0.56,2.39);
								\coordinate (m)    at (-0.68,2);
								\coordinate (mtwo) at (-0.56,1.61);
								\coordinate (xpoint) at (0.72,2);
								
								\draw[edge] (xpoint)--(2.44,2);
								
								\fill (xpoint) circle (1.7pt);
								\fill (2.44,2) circle (1.7pt);
								
								\crossmark{mone}{myblue}
								\crossmark{m}{black}
								\crossmark{mtwo}{myblue}
								
								\node[blab,anchor=east] at (-0.94,2.67) {$m_1$};
								\node[lab,anchor=east]  at (-0.94,2.05) {$m$};
								\node[blab,anchor=east] at (-0.94,1.43) {$m_2$};
								
								\node[lab] at (0.99,2.34) {$x$};
								\node[lab] at (2.43,1.63) {$x''$};
								
								% Lower interval
								\coordinate (yleft)  at (-1.33,0);
								\coordinate (yright) at (3.16,0);
								
								\coordinate (fmone)  at (-0.79,0);
								\coordinate (fm)     at (-0.26,0);
								\coordinate (fmtwo)  at (0.37,0);
								\coordinate (mprime) at (0.91,0);
								
								\draw[edge] (yleft)--(yright);
								
								\fill (yleft)  circle (1.7pt);
								\fill (yright) circle (1.7pt);
								
								\crossmark{fmone}{myblue}
								\crossmark{fm}{black}
								\crossmark{fmtwo}{myblue}
								\crossmark{mprime}{black}
								
								\node[lab] at (-1.38,-0.29) {$y$};
								\node[lab] at (3.20,-0.29) {$y''$};
								
								\node[blab] at (-0.90,0.47) {$f(m_1)$};
								\node[blab] at (0.45,0.47) {$f(m_2)$};
								
								\node[lab] at (-0.26,-0.43) {$f(m)$};
								\node[lab] at (0.91,-0.43) {$m'$};
								
							\end{tikzpicture}%
						}%
					}
					
					\caption{Subcase (ii) in Case 2 of Step 2.}
					\label{fig:combinatorial_lem_loop_1}
				\end{subfigure}%
				\hfill
				%================================================
				% (b) Right subfigure
				%================================================
				\begin{subfigure}[t]{0.48\linewidth}
					\centering
					
					\parbox[c][4.2cm][b]{\linewidth}{%
						\centering
						
						\adjustbox{max width=\linewidth,max totalheight=4cm}{%
							\begin{tikzpicture}[
								x=1.08cm,
								y=1.08cm,
								line cap=round,
								line join=round,
								edge/.style={
									draw=black,
									line width=0.75pt
								},
								lab/.style={font=\large}
								]
								
								% Endpoints
								\coordinate (xone) at (0,0);
								\coordinate (xtwo) at (4.8,0);
								
								% Upper edge
								\draw[edge] (xone)--(xtwo);
								
								% Lower curved edge
								\draw[edge]
								(xone)
								.. controls (1.25,-1.55) and (3.55,-2.55) ..
								coordinate[pos=0.38] (gmprime)
								(xtwo);
								
								% Marked point
								\coordinate (m) at (2.35,0);
								
								% Filled endpoints
								\fill (xone) circle (1.7pt);
								\fill (xtwo) circle (1.7pt);
								
								% Cross marks
								\crossmark{m}{black}
								\crossmark{gmprime}{black}
								
								% Labels
								\node[lab,above left=1pt] at (xone) {$x_1$};
								\node[lab,above right=1pt] at (xtwo) {$x_2$};
								\node[lab,above=2pt] at (m) {$m$};
								\node[lab,left=4pt] at (gmprime) {$g(m')$};
								
							\end{tikzpicture}%
						}
						
						\vspace*{0.15cm}%
					}
					\caption{The case $e''\neq e$ in Step 3.}
					\label{fig:combinatorial_lem_loop_2}
				\end{subfigure}
				\caption{Illustrations for Steps~2 and~3.}
				\label{fig:combinatorial_lem_loop}
			\end{figure}
			
			The possibility (i) is excluded by the argument in Case 1. Suppose (ii) occurs. Set $x''=h_1(y'')$ and let $m'$ be the midpoint of $e'$. Pick distinct points $m_1,m_2\in e$ with $d(m_1,m)=d(m_2,m)=L/4$. Combining
			\[
			d(f(m),y'')\ge d(f(m),f(x''))-(\frac{\rho}{3} +3\delta)\ge d(m,x)+ L-\frac{\rho}{3}-6\delta,
			\]
			and $d(f(m),y)\le  d(m,x)+{\rho}/{3}+6\delta$ yields $d(f(m),y'')>d(f(m),y)$. Hence, $f(m)$ lies on the segment $[y,m']\subset e'$ as in Fig.~\ref{fig:combinatorial_lem_loop_1} and
			\[
			d(f(m),m')=1/2 |d(f(m),y'')-d(f(m),y))|\ge L/2-(\frac {\rho}{3} + 6\delta).
			\]
			Therefore
			\[
			d(f(m),f(m_i))\le \frac{L}{4}+3\delta<\min (d(f(m),m'),d(f(m),y)),
			\]
			i.e. $f(m_1)$ and $f(m_2)$ both lie on the segment $[y,m']\subset e'$. A direct computation shows that $f(m_1)$ and $f(m_2)$ lie on different sides of $f(m)$. We may assume $f(m_2)\in [f(m),m']\subset e'$. Hence
			\[
			d(f(m_2),y)-d(f(m_1),y)\ge \frac{L}{2}-6\delta.
			\]
			Together with $d(m_2,x)=d(m_1,x)$, this gives
			\begin{align*}
				2\dis(f)&\ge d(f(m_2),f(x))-d(f(m_1),f(x))\\
				&\ge d(f(m_2),y)-d(f(m_1),y)-2(\frac{\rho}{3}+3\delta)>6\delta,
			\end{align*}
			contradicting $\dis(f)\le 3\delta$ again. The third possibility is excluded for the same reason as (ii). 
			
			Consequently, $h_0$ and $h_1$ are graph homomorphisms between $G_c$ and $H_{c}$. Moreover, if $f(m)$ lies on another edge, it must be a vertex of $H$ and thus $m$ is contained in the $3\delta$-neighborhood of a vertex of $G$, contradicting with choice of $m$. Hence, the choice of $h_0(e)$ is unique. 
			
			\smallskip
			\noindent \textbf{Step 3.}
			\textbf{Isomorphisms between the compact cores.}
			We verify that $h_0,h_1$ give bijections between $E(G)$ and $E(H)$. Let $e$ be an edge (possibly a loop) with midpoint $m$ joining $x_1,x_2 \in V(G)$. Let $y_i=h_0(x_i)$ and $e'=h_0(e)$ with midpoint $m'$. Let $e''=h_1(e')$ and assume $e''\neq e$. Since $|d(g(m'),x_1)-d(g(m'),x_2)|\le 2(\rho/3+6\delta)<L$, the segment $[g(m'),x_i]\subset e''$ has length $d(g(m'),x_i)$ when $x_1\neq x_2$. Then as in Fig.~\ref{fig:combinatorial_lem_loop_2}, we have
			\begin{equation}
				d(g(m'),m)+d(m,x_1)-d(g(m'),x_1)=2d(m,x_1)\ge L.
				\label{equ:step4_loop_gm'mx}
			\end{equation}
			When $x_1\neq x_2$, we may assume that $f(m)$ lies on the segment $[y_1,m']\subset e'$. Then	$d(m',y_1)=d(m',f(m))+d(f(m),y_1)$ and hence $d(m',f(m))+d(f(m),f(x_1))-d(m',f(x_1))\le 2(\rho/3+3\delta)$. Putting this with (\ref{equ:step4_loop_gm'mx}) together yields a contradiction that
			\[
			3\dis(\R) \ge 2d(m,x_1)-(d(m',f(m))+d(f(m),f(x_1))-d(m',f(x_1)))> 9\delta.
			\]
			Therefore, $h_1\c h_0=\id$ and similarly $h_0\c h_1=\id$ on the compact cores.
			
			\smallskip
			\noindent \textbf{Step 4.} \textbf{Extension to legs.}
			It remains to extend the isomorphisms to legs. Pick a leg $e\in L(G)$ at $x\in V(G)$ and pick $\{x_{k}\}_{k\ge 1}\subset e$ with $d(x_k,x)\to +\infty$. Since the compact core $H_{c}$ is bounded, $f(x_k)$ eventually leaves $H_{c}$. Assume that two subsequences $\{x_{k}'\}$ and $\{x_{k}''\}$ are mapped into two distinct legs of $H$ at vertices $y',y''\in V(H)$, respectively. Set $x'=h_1(y') ,x''=h_1(y'')$. Then 
			\begin{align*}
				d(f(x_k'),f(x_k''))&= d(f(x_k'),y')+d(y',y'')+d(f(x_k''),y'')\\
				&\ge
				d(x_k',x')+d(x_k'',x'')-2(\frac{\rho}{3}+6\delta).
			\end{align*}
			Define  $\ell_{k}'=d(x_k',x)$ and $\ell_{k}''=d(x_k'',x)$. Furthermore, 
			\[
			d(f(x_k'),f(x_k''))-d(x_k',x_k'')\ge 2 \min(\ell_k',\ell_k'')-2(\frac{\rho}{3}+6\delta) \xrightarrow{k\to \infty
			}\infty
			\]
			contradicts the premise that $\dis(f)\le 3\delta$. A similar argument shows that the leg containing $f(x_k)$ for sufficiently large $k$ is incident to $h_0(x)$ and $f,g$ induce bijections between the set of legs, respectively.
			
			Consequently, $h_0$ and $h_1$ are graph isomorphisms.
		\end{proof}
		
		\begin{lemma}[Length comparison]
			\label{lem:dcone_le_dGH}
			If $G$ and $H$ are graphs without $L$-short edges and without valence-two vertices, where $L\overset{\Delta}{=}\delta/\epsilon<\infty$ and  $\epsilon\in (0,1/100]$, then there exist a graph isomorphism $h:G\to H$ and a constant $C=C(\epsilon)$ such that for any bounded edge $e\in E(G)$, we have
			\[
			|\ell_{e}-\ell_{h(e)}|\le Cd_{\mathrm{GH}}(G,H).
			\]
		\end{lemma}
		\begin{proof}
			Lemma \ref{lem:preserve_combinatorial_type} gives a graph isomorphism $h_0:G\to H$. Let $e\in E(G)$ join $x_1,x_2\in V(G)$ with midpoint $m$. Set $y_i=h_0(x_i)$, $e'=h_0(e)$ and let $m'$ be the midpoint of $e'$. Suppose $f(m)\in [m',y_2]\subset e'$. Then
			\[
			\frac{\ell_{e'}}{2}=d(m',y_2)\ge d(f(m),y_2)\ge d(m,x_2)-\frac{\rho}{3}-6\delta= \frac{\ell_{e}}{2}-\frac{\rho}{3}-6\delta,
			\]
			where $\rho=L/3$.
			Rearranging yields $\ell_{e}-\ell_{e'}\le C\delta$, where $C=2/(9\epsilon)+12$. By symmetry, it follows that $|\ell_{e}-\ell_{e'}|\le C\delta$.
		\end{proof}

		\begin{remark}
			\label{rmk:type_circle}
			The absence of valence-two vertices is generally a necessary condition for Lemmas \ref{lem:preserve_combinatorial_type} and \ref{lem:dcone_le_dGH}, but not for a specific family of graphs. Let $\F$ be a family of graphs in which any two graphs have bounded \GH distance, and every graph with valence-two vertices is a circle graph, namely a graph consisting of a vertex and a loop. We claim that if $G,H$ in $\F$ have no $L$-short edges with $\delta=d_{\mathrm{GH}}(G,H)>0$ and $L=\delta/\epsilon$, then they both have no valence-two vertices. Otherwise, Step 1 in the proof of Lemma \ref{lem:preserve_combinatorial_type} shows that $G,H$ have only valence-two vertices. By the assumption on $\F$, they are both circle graphs. Then $\delta=|\diam(G)-\diam(H)|/2$ contradicts that $G,H$ have no $L$-short edges. In particular, $\F$ can be chosen as the collection of the six types of graphs in Fig.~\ref{fig:six_degeneration} and the $0$-legged star. Similarly if the $2$-legged star is the unique graph in $\F$ with valence-two vertices, the claim still holds.
		\end{remark}

		\subsection{General graphs}
		We want to remove the $L$-short edge condition from Lemma \ref{lem:dcone_le_dGH}.
		Given $T>0$, denote by $G^{T}$ the graph obtained by collapsing $G$ along all edges of length at most $T$.
		\begin{lemma}
			\label{lem:collapse_T}
			For any $T>0$, if each of $G$ and $H$ has at most $N$ $T$-short edges, then $d_{\mathrm{GH}}(G,G^{T})\le NT/2$ and $d_{\mathrm{GH}}(G^{T},H^{T})\le NT+\delta$.
		\end{lemma}
		\begin{proof}
			The quotient map $\pi:G\to G^{T}$ collapses at most $N$ edges, thus $d_{\mathrm{GH}}(G,G^{T})\le \dis(\pi)/2\le N T/2$ and $d_{\mathrm{GH}}(G^{T},H^{T})\le NT+\delta$.
		\end{proof}
		
		To drop the $L$-short condition, iteratively collapse short edges of $G,H$ until the collapsed graphs have no short edges so that Lemma \ref{lem:dcone_le_dGH} applies. Suppose that graphs $G,H$ satisfy the condition:
		\begin{equation*}
			\label{equ:condition}
			\begin{minipage}[t]{0.9\linewidth}
				$G,H$ have no quotient graphs with vertices of valence two
				obtained by collapsing them along some bounded edges, and each of $G,H$ has at most $N$ bounded edges.
			\end{minipage}
			\tag{*}
		\end{equation*}
		Hence, at most $2N$ collapsing steps yield quotient graphs $G',H'$ of $G$ and $H$, respectively, satisfying Lemma \ref{lem:dcone_le_dGH}.
		\begin{lemma}
			Given graphs $G,H$ satisfying the condition (\ref{equ:condition}). There exist quotient graphs $G'$ and $H'$ by collapsing $G$ and $H$ along some bounded edges, respectively, and a graph isomorphism $h:G'\to H'$ with 
			\[
			|\ell_{h(e)}-\ell_{e}|\le C\delta
			\]
			for any edge $e\in E(G')$ and a constant $C=C(N)$.
			Moreover, every collapsed edge has length at most $C\delta$.
			\label{lem:relax_short_edges_cond}
		\end{lemma}
		\begin{proof}
			If $G$ and $H$ have no $L$-short edges, where $L:=100 \delta$, then the conclusion follows from Lemma \ref{lem:dcone_le_dGH}. Now suppose that $G$ or $H$ has $L$-short edges. Denote by $G_{1}$ and $H_{1}$ the quotient graphs obtained by collapsing $G$ and $H$ along all $L$-short edges, respectively. If $G_{1}$ and $H_{1}$ have no $L_{1}$-short edges with $L_{1}=100d_{\mathrm{GH}}(G_1,H_1)$, Lemma \ref{lem:dcone_le_dGH} yields a graph isomorphism $h_1:G_{1}\to H_{1}$ and an absolute constant $C_1>0$ such that
			\begin{equation}
				|\ell_{h_1(e)}-\ell_{e}|\le C_1\delta_{1}
				\label{equ:collpase_h_1_delta_1}
			\end{equation}
			for every $e\in E(G_{1})$, where $\delta_{1}=d_{\mathrm{GH}}(G_{1},H_1)$. By Lemma \ref{lem:collapse_T}, $\delta_1\le C_2 \delta$ for some $C_2=C_2(S)$. Combining this with (\ref{equ:collpase_h_1_delta_1}), we deduce
			\begin{equation}
				|\ell_{h_1(e)}-\ell_{e}|\le C_1C_2\delta.
				\label{equ:collpase_h_1_delta}
			\end{equation}
			
			If one of $G_{1}$ and $H_1$ has $L_1$-short edges, continue collapsing $G_1,H_1$ along all $L_1$-short edges to obtain $G_2$ and $H_2$, respectively. Iterating this procedure yields finite sequences $\{G_{i}\}_{i=1}^{k}$ and $\{H_i\}_{i=1}^{k}$ until $G_k$ and $H_k$ have no $L_{k}$-short edges and they are related by a graph isomorphism $h_k:G_{k}\to H_k$, where $\delta_k=d_{\mathrm{GH}}(G_{k},H_k),L_k=100\delta_k$ and $k\le 2N$. Repeated application of (\ref{equ:collpase_h_1_delta_1})--(\ref{equ:collpase_h_1_delta}) shows that
			\[
			|\ell_{h_k(e)}-\ell_{e}|\le C\delta
			\]
			for a constant $C=C(N)$ and every $e\in E(G_k)$. Moreover, the length of every collapsed edge is at most $C\delta$. This completes the proof.
		\end{proof}
		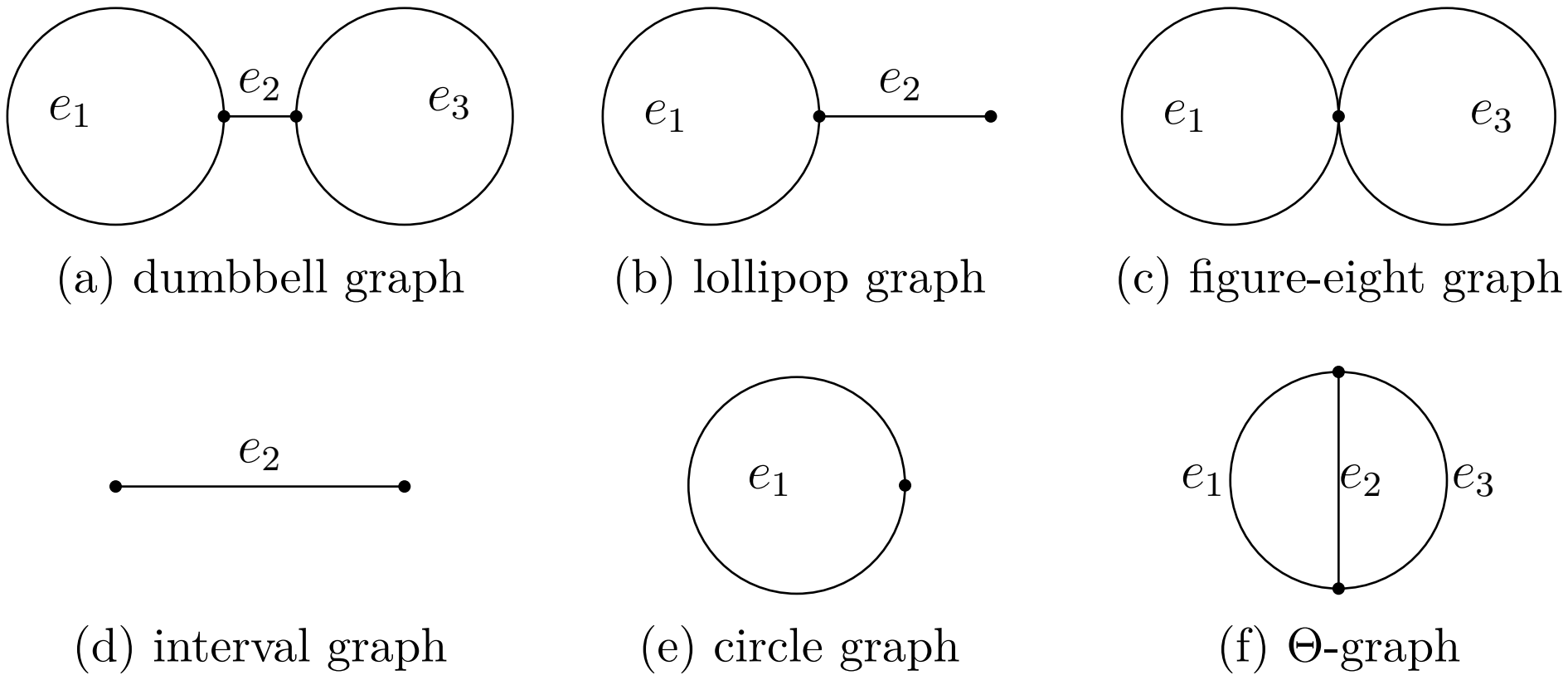
\begin{figure}[htbp]
		\centering
		
		%================ 第一行 =================
		\begin{subfigure}[t]{0.32\textwidth}
			\centering
			\makebox[\linewidth][c]{%
				\begin{tikzpicture}[x=0.72cm,y=0.72cm,line cap=round,line join=round]
					% Figure 1
					\draw[degcircle] (0,0) circle (1.2);
					\draw[degcircle] (3.2,0) circle (1.2);
					
					\draw[degedge] (1.2,0)--(2.0,0);
					
					\node[degpoint] at (1.2,0) {};
					\node[degpoint] at (2.0,0) {};
					
					\node[deglabel] at (-0.50,0.05) {$e_1$};
					\node[deglabel] at (1.6,0.35) {$e_2$};
					\node[deglabel] at (3.70,0.15) {$e_3$};
			\end{tikzpicture}}
			\caption{dumbbell graph}
			\label{fig:deg:a}
		\end{subfigure}
		\hfill
		\begin{subfigure}[t]{0.32\textwidth}
			\centering
			\makebox[\linewidth][c]{%
				\begin{tikzpicture}[x=0.72cm,y=0.72cm,line cap=round,line join=round]
					% Figure 2
					\draw[degcircle] (0,0) circle (1.2);
					
					\draw[degedge] (1.2,0)--(3.1,0);
					
					\node[degpoint] at (1.2,0) {};
					\node[degpoint] at (3.1,0) {};
					
					\node[deglabel] at (-0.50,0) {$e_1$};
					\node[deglabel] at (2.10,0.35) {$e_2$};
			\end{tikzpicture}}
			\caption{lollipop graph}
			\label{fig:deg:b}
		\end{subfigure}
		\hfill
		\begin{subfigure}[t]{0.32\textwidth}
			\centering
			\makebox[\linewidth][c]{%
				\begin{tikzpicture}[x=0.72cm,y=0.72cm,line cap=round,line join=round]
					% Figure 3
					\draw[degcircle] (0,0) circle (1.2);
					\draw[degcircle] (2.4,0) circle (1.2);
					
					\node[degpoint] at (1.2,0) {};
					
					\node[deglabel] at (-0.50,0) {$e_1$};
					\node[deglabel] at (2.90,0) {$e_3$};
			\end{tikzpicture}}
			\caption{figure-eight graph}
			\label{fig:deg:c}
		\end{subfigure}
		
		\vspace{1em}
		
		%================ 第二行 =================
		\begin{subfigure}[t]{0.32\textwidth}
			\centering
			\makebox[\linewidth][c]{%
				\begin{tikzpicture}[x=0.72cm,y=0.72cm,line cap=round,line join=round]
					% Figure 4
					\path[use as bounding box] (-0.2,-1.2) rectangle (3.4,1.2);
					
					\draw[degedge] (0,0)--(3.2,0);
					
					\node[degpoint] at (0,0) {};
					\node[degpoint] at (3.2,0) {};
					
					\node[deglabel] at (1.6,0.35) {$e_2$};
			\end{tikzpicture}}
			\caption{interval graph}
			\label{fig:deg:d}
		\end{subfigure}
		\hfill
		\begin{subfigure}[t]{0.32\textwidth}
			\centering
			\makebox[\linewidth][c]{%
				\begin{tikzpicture}[x=0.72cm,y=0.72cm,line cap=round,line join=round]
					% Figure 5
					\draw[degcircle] (0,0) circle (1.2);
					
					\node[degpoint] at (1.2,0) {};
					
					\node[deglabel] at (-0.30,0.05) {$e_1$};
			\end{tikzpicture}}
			\caption{circle graph}
			\label{fig:deg:e}
		\end{subfigure}
		\hfill
		\begin{subfigure}[t]{0.32\textwidth}
			\centering
			\makebox[\linewidth][c]{%
				\begin{tikzpicture}[x=0.72cm,y=0.72cm,line cap=round,line join=round]
					% Figure 6
					\draw[degcircle] (0,0) circle (1.2);
					
					\draw[degedge] (0,1.2)--(0,-1.2);
					
					\node[degpoint] at (0,1.2) {};
					\node[degpoint] at (0,-1.2) {};
					
					\node[deglabel] at (-1.50,0) {$e_1$};
					\node[deglabel] at (0.25,0) {$e_2$};
					\node[deglabel] at (1.50,0) {$e_3$};
			\end{tikzpicture}}
			\caption{$\Theta$-graph}
			\label{fig:deg:f}
		\end{subfigure}
		\caption{The six types of dual graphs of multicurves on a genus-two surface.}
		\label{fig:six_degeneration}
	\end{figure}
			There are exactly six $\Mod_{2}$-orbits of multicurves on a genus-two surface $S$, whose dual graphs are not combinatorially equivalent, as illustrated in Fig.~\ref{fig:six_degeneration}. The edges labeled $e_2$ are called \textit{bridges}. Thus, each dual graph is identified with a unique $\Mod_{2}$-orbit of multicurves.
			
			As in Remark \ref{rmk:type_circle}, Lemma \ref{lem:dcone_le_dGH} extends to these graphs once they are endowed with metrics, and hence Lemma \ref{lem:relax_short_edges_cond} applies to them. Therefore, we have the following:
		
		\begin{corollary}
			\label{cor:genus2}
			There is a constant $C>0$ such that the following holds. For any $\sigma,\tau\in \M_2$, let $\Gamma$ and $\Gamma'$ be the shortest pants decompositions on $\sigma$ and $\tau$, whose dual graphs are denoted by $G$ and $H$, respectively. There exist topologically equivalent multicurves $\Gamma_1\subset\Gamma$ and $\Gamma_2\subset \Gamma'$. We may assume $\Gamma_1=\Gamma_2$ and denote them by $\Gamma_0$. Then
			\begin{equation}
				|\ell_{G}(e)-\ell_{H}(e)|\le C\delta
			\end{equation}
			for every edge $e$ dual to a curve in $\Gamma_0$. Moreover, other dual edges have length at most $C\delta$. In particular, if $\Gamma$ and $\Gamma'$ are not combinatorially equivalent, then $\Gamma_{0}$ can be chosen as a multicurve dual to a figure-eight graph.
			\label{cor:genus_two_length_comoparison}
		\end{corollary}
		\subsection{Quasi-isometry Criterion}
		The above analysis for genus-two surfaces cannot carry over generally. On a genus-four surface, there are two $\Mod_{4}$-orbits of separating curves, while their dual graphs are combinatorially equivalent. This is another obstruction to quasi-isometry between $d_{\mathrm{GH}}$ and $d_{\mathrm{L}}$ on $\M_{4}$. Combining this observation with the construction in Proposition \ref{prop:quasi_isometry_wrong}, we formulate the following criterion.
		\vspace{1mm}
		\begin{mdframed}[
			linewidth=0.5pt,
			linecolor=black,
			topline=true,
			bottomline=true,
			leftline=true,
			rightline=true,
			innerleftmargin=5pt,
			innerrightmargin=5pt,
			innertopmargin=5pt,
			innerbottommargin=5pt,
			frametitle={Criterion for quasi-isometry on $\M_{g,p}$},
			frametitlealignment=\centering
			]
			\begin{enumerate}[(i)]
				\item No dual graphs of multicurves on $S$ have valence-\textit{two} vertices except for the $2$-legged star for $p=2$, or circle graphs for $(g,p)=(2,0)$.
				\item Distinct $\Mod_{g,p}$-orbits of multicurves correspond to \textit{distinct} combinatorial types of graphs.
			\end{enumerate}
		\end{mdframed}
		\vspace{1mm}
		
		\begin{theorem}
			Under conditions (i) and (ii), the \GH metric, \tec metric and the length-spectrum metric are pairwise quasi-isometric on $\M_{g,p}$.
			\label{thm:quasi_isometry_criterion}
		\end{theorem}
		\begin{proof}
			By Theorem \ref{thm:dgh_le_dl}, it remains to prove the reverse inequality, which will be established by Lemma \ref{lem:Minsky_PRT}. Let $\sigma,\tau\in \M_{g,p}$ with $(g,p)\neq (0,3)$, since $\M_{0,3}$ is a single point. By Corollary \ref{cor:corofPRT} and Theorem \ref{thm:dgh_le_dl}, we may assume that $\sigma$ and $\tau$ have pants decompositions $\Gamma=\{[\alpha_{i}]\}$ and $\Gamma'=\{[\alpha_i']\}$, respectively, such that $\ell_{\sigma}(\alpha_i)<1$ and $\ell_{\tau}(\alpha_i')<1$ for all $i$. Let $G$ and $H$ denote their dual graphs, respectively, and set $\delta=d_{\mathrm{GH}}(G,H)$. Combining Lemma \ref{lem:relax_short_edges_cond} with Remark \ref{rmk:type_circle} and conditions (i)(ii), we may select a multicurve $\Gamma_1$ from $\Gamma$ and $\Gamma_2$ from $\Gamma'$ such that $\Gamma_1$ and $\Gamma_2$ are topologically equivalent and satisfy the following: their corresponding dual edges have lengths differing by at most $C\delta$ and all other dual edges have length at most $C\delta$, where the constant $C$ depends only on $S$. Without loss of generality, we may assume $\Gamma_1=\Gamma_2$ and denote them by $\Gamma_0$. Set $w_i=w(\ell_{\sigma}(\alpha_i))$ and $w_i'=w(\ell_{\tau}(\alpha_i'))$.
		
		If $\Gamma_{0}=\Gamma$, then applying Lemma \ref{lem:Minsky_PRT} yields
		\[
		d_{\mathrm{T}}(\sigma,\tau)\le \frac 1 2\sup_{i} \bigg|\log \frac{\ell_{\sigma}(\alpha_i)}{\ell_{\tau}(\alpha_i)}\bigg|+C_1
		\]
		for a constant $C_1=C_1(S)$. Combined with (\ref{equ:additive_ineq_collar_function}) and Fact \ref{fact:Bers_const}, this gives 
		\begin{equation}
			d_{\mathrm{T}}(\sigma,\tau)\le \frac 1 2\sup_{i} (|w_i-w_i'|+2C_2)+C_1\le \frac C 4 \delta+C_1+C_2
			\label{equ:dTledelta_forsametypepants} 
		\end{equation}
		for a constant $C_2=C_2(S)$.
		
		Suppose $\Gamma_0\neq \Gamma$. Replace $\alpha_1$ by another curve $\beta$ with $\Gamma'':=\{[\beta]\}\cup \Gamma\setminus\{[\alpha_1]\}$ is still a pants decomposition. As a corollary of Lemma \ref{lem:Minsky_PRT}, given $\sigma',\tau'\in \M_{g,p}$ with $\ell_{\sigma'}(\alpha_i)=\ell_{\tau'}(\alpha_i)\le 1$ for $i\neq 1$ and $\ell_{\sigma'}(\alpha_1)=1=\ell_{\tau'}(\beta)$, there is a constant $C_3=C_3(S)$ such that $d_{\mathrm{T}}(\sigma',\tau')\le C_3$ (see \cite[Lemma 5]{MR2581831}). We say that such two surfaces are related up to a jump. Moreover, we choose $\sigma_1\in \M_{g,p}$ such that $\ell_{\sigma_1}(\alpha_i)=\ell_{\sigma}(\alpha_i)$ for $\alpha_i\in \Gamma_0$ and  $\ell_{\sigma_1}(\alpha_i)=1$ for $\alpha_i\in \Gamma\setminus \Gamma_0$. Since there are only $N=N(S)$ many topological types of pants decompositions, there is a sequence $\{\sigma_i\}_{i=2}^{k+1}$ with $k\le N$ such that (i) $\sigma_{k+1}$ and $\tau$ admit the same topological type of shortest pants decomposition, (ii) each pair $(\sigma_i,\sigma_{i+1})$ is related up to a jump and $ \ell_{\sigma_{i}}(\alpha)=\ell_{\sigma_{i+1}}(\alpha)$ for $1\le i\le k,\alpha\in \Gamma_0$. 
		
		For a curve $\alpha_i\in \Gamma\setminus\Gamma_0$,
		\[
		\bigg|\log \frac{1}{\ell_{\sigma}(\alpha_i)}\bigg|\le w_i+C_2\le \frac C 2 \delta +C_2. 
		\]
		Then analogous to (\ref{equ:dTledelta_forsametypepants}), we obtain 
		\begin{equation}
			d_{\mathrm{T}}(\sigma,\sigma_1)\le \frac 1 2\sup_{i} \bigg|\log \frac{\ell_{\sigma}(\alpha_i)}{\ell_{\sigma_{1}}(\alpha_i)}\bigg|+C_1\le \frac C 4 \delta+C_1+C_2
			\label{equ:dT_sigmasigma1}
		\end{equation}
		and similarly
		\begin{equation}
			d_{\mathrm{T}}(\tau,\sigma_{k+1})\le \frac C 4 \delta+C_1+C_2.
			\label{equ:dT_tautau1}
		\end{equation}
		Putting (\ref{equ:dT_sigmasigma1})--(\ref{equ:dT_tautau1}) and the bounded jumps together yields 
		\[
		d_{\mathrm{T}}(\sigma,\tau)\le \frac{C}{2} \delta+2C_1+2C_2+ NC_3.
		\] 
		Combined with $d_{\mathrm{L}}\le 2d_{\mathrm{T}}$ and (\ref{equ:dTledelta_forsametypepants}), this proves the desired result.
	\end{proof}
	
	%%%%%%%%%%%%%%%%%%%%%%%%%
	\section{Quasi-isometry on remaining moduli spaces}
	\label{sec:punctured_cases}
	In this section, we apply Theorem \ref{thm:quasi_isometry_criterion} to prove Proposition \ref{prop:quasi_isometry_punctured_case} and hence complete the proof of Theorem \ref{thm:dL_le_dGH}.
	
	\subsection{Punctured tori with $1\le p\le 2 $}
	\label{subsec:hypebolic_torus}
\begin{figure}[htbp]
		\centering
		
		% Left panel: punctured tori and multicurves
		\begin{minipage}[c]{0.4\linewidth}
			\centering
			
			\resizebox{\linewidth}{!}{%
				\begin{tikzpicture}[
					line cap=round,
					line join=round,
					surface/.style={
						draw=black,
						line width=0.45pt
					},
					bluecurve/.style={
						draw=myblue,
						line width=0.55pt
					},
					redcurve/.style={
						draw=red!75!black,
						line width=0.55pt
					},
					blackcurve/.style={
						draw=black,
						line width=0.45pt
					},
					backside/.style={
						dashed,
						dash pattern=on 2pt off 1.6pt
					},
					arrow/.style={
						-{Latex[length=1.5mm]},
						line width=0.45pt
					}
					]
					
					%--------------------------------------------
					% Torus outline
					%--------------------------------------------
					
					\newcommand{\torusoutline}{%
						% Outer contour
						\draw[surface]
						(0,0) ellipse (1.60 and 0.72);
						
						% Central hole
						\draw[surface]
						(0,0.10) ellipse (0.65 and 0.22);
					}
					
					%--------------------------------------------
					% Two punctures on the right
					%--------------------------------------------
					
					\newcommand{\rightpunctures}{%
						\draw[surface] (1.05,0.17) circle (0.045);
						\draw[surface] (1.05,-0.20) circle (0.045);
					}
					
					%--------------------------------------------
					% Punctures on opposite sides
					%--------------------------------------------
					
					\newcommand{\splitpunctures}{%
						\draw[surface] (0,0.52) circle (0.045);
						\draw[surface] (0,-0.48) circle (0.045);
					}
					
					%--------------------------------------------
					% Blue nonseparating curve
					%--------------------------------------------
					
					\newcommand{\blueleft}{%
						% Front arc
						\draw[bluecurve]
						(-1.60,0)
						.. controls (-1.42,-0.20) and (-0.86,-0.17) ..
						(-0.65,0.10);
						
						% Back arc
						\draw[bluecurve,backside]
						(-1.60,0)
						.. controls (-1.42,0.20) and (-0.86,0.28) ..
						(-0.65,0.10);
					}
					
					%--------------------------------------------
					% Red separating curve
					%--------------------------------------------
					
					\newcommand{\redright}{%
						\draw[redcurve]
						(1.05,-0.015) ellipse (0.33 and 0.40);
					}
					
					%--------------------------------------------
					% Second nonseparating curve
					%--------------------------------------------
					
					\newcommand{\blackright}{%
						% Front arc
						\draw[blackcurve]
						(0.65,0.10)
						.. controls (0.86,-0.17) and (1.42,-0.20) ..
						(1.60,0);
						
						% Back arc
						\draw[blackcurve,backside]
						(0.65,0.10)
						.. controls (0.86,0.28) and (1.42,0.20) ..
						(1.60,0);
					}
					
					%--------------------------------------------
					% Top left
					%--------------------------------------------
					
					\begin{scope}[shift={(0,4.4)}]
						\torusoutline
						\rightpunctures
						\blueleft
						\redright
					\end{scope}
					
					%--------------------------------------------
					% Top right
					%--------------------------------------------
					
					\begin{scope}[shift={(3.8,4.4)}]
						\torusoutline
						\splitpunctures
						\blueleft
						\blackright
					\end{scope}
					
					%--------------------------------------------
					% Middle left
					%--------------------------------------------
					
					\begin{scope}[shift={(0,2.2)}]
						\torusoutline
						\rightpunctures
						\redright
					\end{scope}
					
					%--------------------------------------------
					% Middle right
					%--------------------------------------------
					
					\begin{scope}[shift={(3.8,2.2)}]
						\torusoutline
						\rightpunctures
						\blueleft
					\end{scope}
					
					%--------------------------------------------
					% Bottom
					%--------------------------------------------
					
					\begin{scope}[shift={(1.9,0)}]
						\torusoutline
						\rightpunctures
					\end{scope}
					
					%--------------------------------------------
					% Arrows
					%--------------------------------------------
					
					\draw[arrow] (0,3.55)--(0,3.05);
					\draw[arrow] (1.05,3.55)--(2.72,3.05);
					\draw[arrow] (3.8,3.55)--(3.8,3.05);
					
					\draw[arrow] (0.60,1.35)--(1.36,0.85);
					\draw[arrow] (3.20,1.35)--(2.44,0.85);
					
				\end{tikzpicture}%
			}
		\end{minipage}%
		\hfill
		%================================================
		% Right panel: dual graphs
		%================================================
		\begin{minipage}[c]{0.38\linewidth}
			\centering
			
			\resizebox{\linewidth}{!}{%
				\begin{tikzpicture}[
					line cap=round,
					line join=round,
					graphline/.style={
						draw=black,
						line width=0.45pt
					},
					blueedge/.style={
						draw=myblue,
						line width=0.55pt
					},
					rededge/.style={
						draw=red!75!black,
						line width=0.55pt
					},
					vertex/.style={
						circle,
						fill=black,
						inner sep=0pt,
						minimum size=2pt
					},
					arrow/.style={
						-{Latex[length=1.5mm]},
						line width=0.45pt
					},
					infinity/.style={
						font=\normalsize,
						inner sep=1pt
					}
					]
					
					%--------------------------------------------
					% Top left graph
					%--------------------------------------------
					
					\begin{scope}[shift={(0,4.2)}]
						\draw[blueedge] (-0.38,0) circle (0.38);
						\draw[rededge] (0,0)--(0.95,0);
						
						\draw[graphline] (0.95,0)--(1.52,0.48);
						\draw[graphline] (0.95,0)--(1.52,-0.48);
						
						\node[vertex] at (0,0) {};
						\node[vertex] at (0.95,0) {};
						
						\node[infinity] at (1.69,0.50) {$\infty$};
						\node[infinity] at (1.69,-0.50) {$\infty$};
					\end{scope}
					
					%--------------------------------------------
					% Top right graph
					%--------------------------------------------
					
					\begin{scope}[shift={(3.4,4.2)}]
						\coordinate (top) at (0,0.42);
						\coordinate (bottom) at (0,-0.42);
						
						\draw[blueedge]
						(top)
						.. controls (-0.24,0.18) and (-0.24,-0.18) ..
						(bottom);
						
						\draw[graphline]
						(top)
						.. controls (0.24,0.18) and (0.24,-0.18) ..
						(bottom);
						
						\draw[graphline] (top)--(0.80,0.78);
						\draw[graphline] (bottom)--(1.02,-0.70);
						
						\node[vertex] at (top) {};
						\node[vertex] at (bottom) {};
						
						\node[infinity] at (0.97,0.81) {$\infty$};
						\node[infinity] at (1.19,-0.73) {$\infty$};
					\end{scope}
					
					%--------------------------------------------
					% Middle left graph
					%--------------------------------------------
					
					\begin{scope}[shift={(0,2.1)}]
						\draw[rededge] (-0.95,0)--(0,0);
						
						\draw[graphline] (0,0)--(0.58,0.45);
						\draw[graphline] (0,0)--(0.58,-0.45);
						
						\node[vertex] at (-0.95,0) {};
						\node[vertex] at (0,0) {};
						
						\node[infinity] at (0.75,0.47) {$\infty$};
						\node[infinity] at (0.75,-0.47) {$\infty$};
					\end{scope}
					
					%--------------------------------------------
					% Middle right graph
					%--------------------------------------------
					
					\begin{scope}[shift={(2.35,2.1)}]
						\draw[blueedge] (-0.38,0) circle (0.38);
						
						\draw[graphline] (0,0)--(0.75,0.52);
						\draw[graphline] (0,0)--(0.75,-0.52);
						
						\node[vertex] at (0,0) {};
						
						\node[infinity] at (0.92,0.54) {$\infty$};
						\node[infinity] at (0.92,-0.54) {$\infty$};
					\end{scope}
					
					%--------------------------------------------
					% Bottom graph
					%--------------------------------------------
					
					\begin{scope}[shift={(1.90,0)}]
						\draw[graphline] (0,0)--(0.38,0.60);
						\draw[graphline] (0,0)--(0.68,-0.56);
						
						\node[vertex] at (0,0) {};
						
						\node[infinity] at (0.52,0.67) {$\infty$};
						\node[infinity] at (0.84,-0.61) {$\infty$};
					\end{scope}
					
					%--------------------------------------------
					% Arrows
					%--------------------------------------------
					
					\draw[arrow] (-0.20,3.55)--(-0.20,2.76);
					\draw[arrow] (0.83,3.56)--(1.49,2.77);
					\draw[arrow] (3.23,3.53)--(2.62,2.77);
					
					\draw[arrow] (0.50,1.48)--(1.32,0.75);
					\draw[arrow] (2.12,1.46)--(2.12,0.75);
					
				\end{tikzpicture}%
			}
		\end{minipage}
		
		\caption{Multicurves and their dual graphs on $S_{1,2}$.}
		\label{fig:multicurve_graph_S_1_n}
	\end{figure}
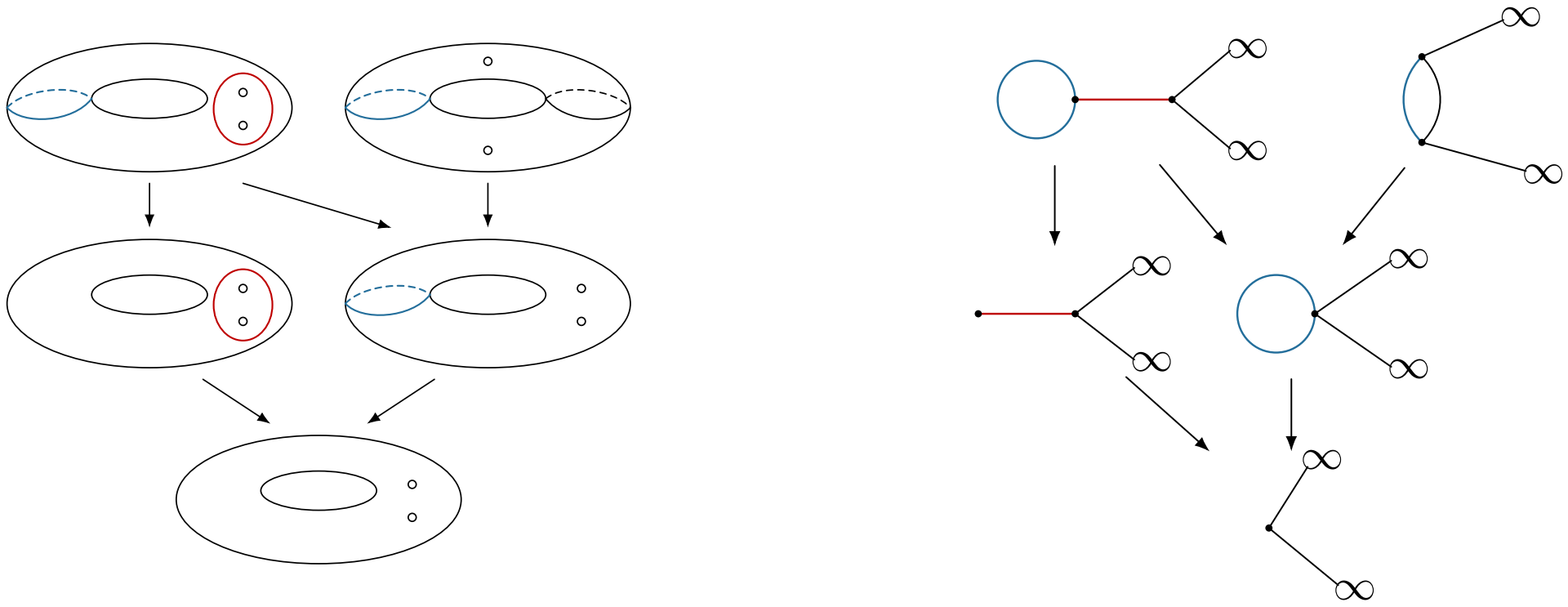

	Let $S=S_{1,p}$ with $1\le p\le 2$. As illustrated in Fig.~\ref{fig:multicurve_graph_S_1_n}, all dual graphs of multicurves contain no valence-two vertices except for the $2$-legged star. Moreover, the condition (ii) of Theorem \ref{thm:quasi_isometry_criterion} also holds, as summarized in Table~\ref{tab:counting_S_1_1_or_2_pants_multicurves}.
	
	\begin{table}[htbp]
		\centering
		\caption{Multicurve orbits and collapsed graph types.}
		\label{tab:counting_S_1_1_or_2_pants_multicurves}
		\begin{tabular}{|c|c|c|}
			\hline
			& \shortstack{$\#$ multicurves \\ up to $\Mod_{g,p}$} &  \shortstack{$\#$ collapsed graphs with bounded\\edges up to graph isomorphism} \\
			\hline
			$S_{1,1}$ & 1 & 1 \\
			\hline
			$S_{1,2}$ & 4 & 4 \\
			\hline
			$S_{2,0}$ & 6 & 6 \\
			\hline
		\end{tabular}
	\end{table}
	\subsection{Punctured spheres}
	\label{subsec:punctured_spheres}
	The dual graph of every pants decomposition on a sphere with $p\ge 3$ punctures is a \textit{tree} with $p$ legs, i.e. containing no non-trivial closed curves. All dual graphs of multicurves contain no valence-two vertices and  combinatorial equivalent dual graphs encode the same $\Mod_{0,p}$-orbit of multicurves. Consequently, conditions (i) and (ii) in Theorem \ref{thm:quasi_isometry_criterion} hold.
	
	\subsection{Proof of Theorem \ref{thm:dL_le_dGH}}
	Combining the above analysis with Theorem \ref{thm:quasi_isometry_criterion} and Corollary \ref{cor:genus2} yields Proposition \ref{prop:quasi_isometry_punctured_case}. Theorem \ref{thm:dL_le_dGH} follows from Propositions \ref{prop:quasi_isometry_wrong} and \ref{prop:quasi_isometry_punctured_case}.
	
	\section{Relation with Outer space}
	\label{sec:relation_with_graph}
	In this section, we prove Theorem \ref{thm:Psi_hat_coarsely_Lip}. To compare the length-spectrum metrics on $\M_{g}$ and $\mathcal{X}_{g}$, we define the \textit{normalized collapsing map} 
	\[
	\widehat{\Psi}:(\M_{g},d_{\mathrm{L}})\to (\mathcal{X}_{g},d_{\mathrm{L}})
	\]
	as the composite of the collapsing map $\Psi$ (see \S~\ref{subsec:graphmodel}) and the rescaling map $\Pi:\G_{g}\to \mathcal{X}_{g}$. Since $\Psi(\M_{g})$ contains all cubic graphs in $\G_{g}$ with every edge length at least $2\arcsinh 1 $ (see Lemma \ref{lem:cor_thickthin_decom}), after rescaling, $\widehat{\Psi}(\M_{g})$ contains all cubic graphs in $\mathcal{X}_{g}$. Therefore $\widehat{\Psi}$ has dense image.
	
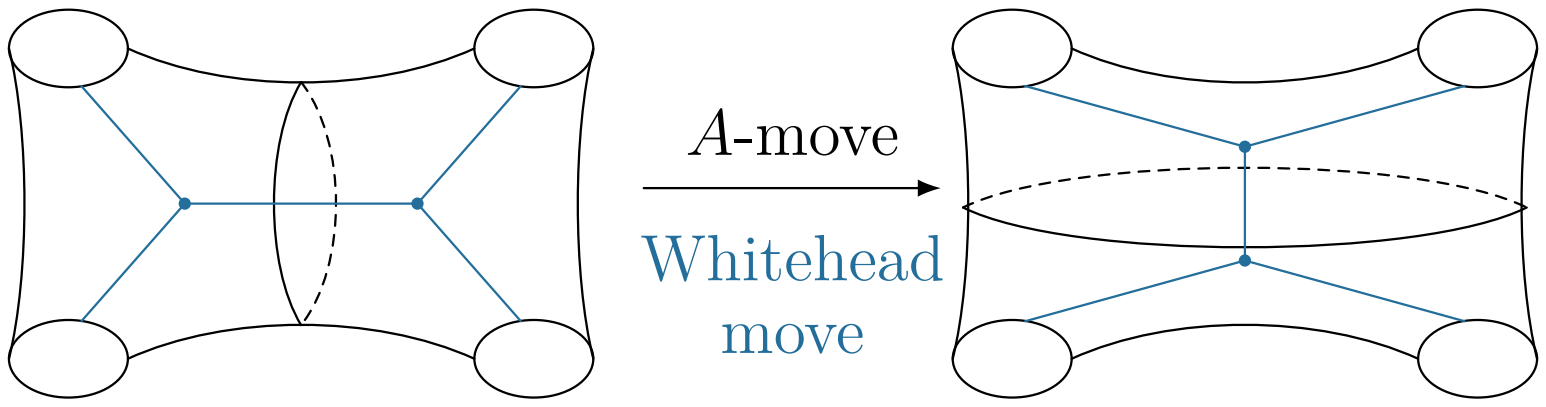
\begin{figure}[htbp]
		\centering
		
		\resizebox{0.8\linewidth}{!}{%
			\begin{tikzpicture}[
				line cap=round,
				line join=round,
				surface/.style={
					draw=black,
					line width=0.5pt
				},
				hidden/.style={
					draw=black,
					line width=0.5pt,
					dashed,
					dash pattern=on 2.4pt off 2pt
				},
				graphedge/.style={
					draw=myblue,
					line width=0.5pt
				},
				graphvertex/.style={
					circle,
					fill=myblue,
					inner sep=0pt,
					minimum size=2.7pt
				},
				movearrow/.style={
					-{Latex[length=1.8mm]},
					draw=black,
					line width=0.5pt
				},
				movelabel/.style={
					font=\large
				}
				]
				
				%================================================
				% Common four-holed sphere
				%================================================
				
				\newcommand{\fourholedsurface}{%
					% Upper outer boundary
					\draw[surface]
					(0.46,1.20)
					.. controls (1.23,0.85) and (2.37,0.85) ..
					(3.14,1.20);
					
					% Lower outer boundary
					\draw[surface]
					(0.46,-1.20)
					.. controls (1.23,-0.85) and (2.37,-0.85) ..
					(3.14,-1.20);
					
					% Left outer boundary
					\draw[surface]
					(-0.46,1.20)
					.. controls (-0.30,0.55) and (-0.30,-0.55) ..
					(-0.46,-1.20);
					
					% Right outer boundary
					\draw[surface]
					(4.06,1.20)
					.. controls (3.90,0.55) and (3.90,-0.55) ..
					(4.06,-1.20);
					
					% Boundary components
					\draw[surface] (0,1.20) ellipse (0.46 and 0.30);
					\draw[surface] (3.60,1.20) ellipse (0.46 and 0.30);
					\draw[surface] (0,-1.20) ellipse (0.46 and 0.30);
					\draw[surface] (3.60,-1.20) ellipse (0.46 and 0.30);
				}
				
				%================================================
				% Left surface
				%================================================
				
				\begin{scope}[shift={(0,0)}]
					
					\fourholedsurface
					
					% Front part of the separating curve
					\draw[surface]
					(1.80,0.94)
					.. controls (1.52,0.48) and (1.52,-0.48) ..
					(1.80,-0.94);
					
					% Back part of the separating curve
					\draw[hidden]
					(1.80,0.94)
					.. controls (2.16,0.48) and (2.16,-0.48) ..
					(1.80,-0.94);
					
					% Vertices of the dual graph
					\coordinate (leftv)  at (0.90,0);
					\coordinate (rightv) at (2.70,0);
					
					% Edges of the dual graph
					\draw[graphedge] (leftv)--(rightv);
					
					\draw[graphedge] (leftv)--(0.10,0.91);
					\draw[graphedge] (leftv)--(0.10,-0.91);
					
					\draw[graphedge] (rightv)--(3.50,0.91);
					\draw[graphedge] (rightv)--(3.50,-0.91);
					
					\node[graphvertex] at (leftv) {};
					\node[graphvertex] at (rightv) {};
					
				\end{scope}
				
				%================================================
				% Arrow and labels
				%================================================
				
				\draw[movearrow] (4.45,0.12)--(6.75,0.12);
				
				\node[movelabel] at (5.60,0.55) {$A$-move};
				
				\node[
				movelabel,
				text=myblue,
				align=center
				] at (5.60,-0.70)
				{Whitehead\\[-1pt]move};
				
				%================================================
				% Right surface
				%================================================
				
				\begin{scope}[shift={(7.30,0)}]
					
					\fourholedsurface
					
					% Front part of the separating curve
					\draw[surface]
					(-0.38,-0.03)
					.. controls (0.45,-0.44) and (3.15,-0.44) ..
					(3.98,-0.03);
					
					% Back part of the separating curve
					\draw[hidden]
					(-0.38,-0.03)
					.. controls (0.45,0.38) and (3.15,0.38) ..
					(3.98,-0.03);
					
					% Vertices of the dual graph
					\coordinate (upperv) at (1.80,0.44);
					\coordinate (lowerv) at (1.80,-0.44);
					
					% Edges of the dual graph
					\draw[graphedge] (upperv)--(lowerv);
					
					\draw[graphedge] (upperv)--(0.10,0.91);
					\draw[graphedge] (upperv)--(3.50,0.91);
					
					\draw[graphedge] (lowerv)--(0.10,-0.91);
					\draw[graphedge] (lowerv)--(3.50,-0.91);
					
					\node[graphvertex] at (upperv) {};
					\node[graphvertex] at (lowerv) {};
					
				\end{scope}
				
			\end{tikzpicture}%
		}
		
		\caption{$A$-move and Whitehead move.}
		\label{fig:A-move}
	\end{figure}

	Different topological types of pants decompositions on $S$ differ by a finite sequence of \textit{A-moves}, each of which is supported on a four-punctured sphere and replaces the interior pants curve with the other intersecting it twice. As in Fig.~\ref{fig:A-move}, an $A$-move corresponds to a \textit{Whitehead move} between their dual graphs. Every jump in the proof of Theorem \ref{thm:quasi_isometry_criterion} corresponds to an $A$-move. Thus, to mimic the proof, it suffices to bound from above the Lipschitz distance between a graph and its image under a Whitehead move. We shall use the following lemma to establish this bound.
	\begin{lemma}
		(\cite[Proposition 3.15]{MR2839451})
		\label{lem:sausage_three_types}
		Given $(G,f_1),(H,f_2)\in CV_{n}$, there exists $[\alpha]\in \CC$ with $\ell_{H}(\alpha)/\ell_{G}(\alpha)=\exp(d_{\mathrm{Th}}(G,H))$ and the unique geodesic representative homotopic to $f_1(\alpha)$, called a candidate, is homeomorphic to one of graphs \ref{fig:deg:a},\ref{fig:deg:c},\ref{fig:deg:e} in Fig.~\ref{fig:six_degeneration}.
	\end{lemma}
	\begin{proof}[Proof of Theorem \ref{thm:Psi_hat_coarsely_Lip}]
		By above analysis, it suffices to bound the Lipschitz distance associated with a whitehead move from above.
		Fix $\sigma,\tau\in \M_{g}$ and set $G={\Psi}(\sigma),H={\Psi}(\tau)$.
		Let $\Gamma$ and $\Gamma'$ be the shortest pants decompositions corresponding to $G$ and $H$, respectively. By (\ref{equ:ell_not_common_pants_le_2dL}), there exists a constant $D_1=D_1(g)$ such that for any edge e dual to  a curve in $ (\Gamma\setminus \Gamma')\cup (\Gamma'\setminus \Gamma) $, 
		\begin{equation}
			\ell_{e}\le 2d_L(\sigma,\tau)+D_1.
			\label{equ:ell_non_common_le_2dL}
		\end{equation}
		
		With the notations above, we construct $G_1$ by performing one Whitehead move on $e$ for $G$ and assigning length $\ell_{e}$ to the new edge $e'$ so that $\vol(G)=\vol(G_1)$. The Whitehead move induces a homotopy equivalence $f:G\to G_1$, since $G$ and $G_1$ collapse onto the same graph along $e$ and $e'$, respectively (see Fig.~\ref{fig:Whitehead_move_length_compare}). Furthermore, the restriction of $f$ to $G\setminus e$ gives an identification with $G_1\setminus e'$.
		
		We now bound $d_{\mathrm{L}}(\Pi(G),\Pi(G_1))$. Fix a marking $f_0:R_{n}\to G$ and a curve $\alpha\in \CC$ such that the geodesic representative $\gamma$ homotopic to $f_0(\alpha)$ in $G$ is a candidate for $d_{\mathrm{Th}}((G,f_0),(G_1,f\c f_0))$ as in Lemma \ref{lem:sausage_three_types}. For convenience, we identify $\gamma$ with $\alpha$. There is a curve $\gamma'$ homotopic to  $f(\gamma)$ in $G_1$ and identified with $\gamma\setminus e$ outside $e'$. Note that the length of $\gamma'$ as a path is greater than $\ell_{G}(\gamma)$ only if $\gamma$ crosses $e$ transversely as illustrated in Fig.~\ref{fig:Whitehead_move_length_compare}. According to the topological type of $\gamma$, it intersects $e$ transversely at most four times. This maximum is attained precisely when $\gamma$ is a dumbbell curve avoiding $e$, with both left-transverse and right-transverse turns on its bridge. Combining this with (\ref{equ:ell_non_common_le_2dL}) yields
		\[
		\log	\frac{\ell_{G_1}(\gamma)}{\ell_{G}(\gamma)}
		\le 
		\log \frac{\ell_{G}(\gamma)+4\ell_{e}} {\max(\ell_{G}(\gamma),2\epsilon_0)}
		\le \frac{2}{\epsilon_0}(2d_{\mathrm{L}}(\sigma,\tau)+D_1).
		\]
		\begin{figure}[htbp]
			\centering
			
			\resizebox{0.8\linewidth}{!}{%
				\begin{tikzpicture}[
					line cap=round,
					line join=round,
					graph/.style={
						draw=black,
						line width=0.5pt
					},
					bluecrossing/.style={
						draw=myblue,
						line width=0.5pt
					},
					redcrossing/.style={
						draw=red,
						line width=0.5pt
					},
					disk/.style={
						draw=black,
						line width=0.6pt,
						dashed,
						dash pattern=on 3pt off 3pt
					},
					vertex/.style={
						circle,
						fill=black,
						inner sep=0pt,
						minimum size=2.5pt
					},
					arrow/.style={
						-{Latex[length=2mm]},
						draw=black,
						line width=0.6pt
					},
					doublearrow/.style={
						{Latex[length=2mm]}-{Latex[length=2mm]},
						draw=black,
						line width=0.6pt
					},
					lab/.style={
						font=\large,
						inner sep=1pt
					}
					]
					
					%================================================
					% Upper left: edge e
					%================================================
					
					\begin{scope}[shift={(0,0)}]
						
						% Dashed neighborhood
						\draw[disk] (0,0) ellipse (1.70 and 1.22);
						
						% Vertices
						\coordinate (leftv)  at (-0.55,0.08);
						\coordinate (rightv) at (0.55,0.08);
						
						% Edge e
						\draw[graph] (leftv)--(rightv);
						
						% Adjacent edges
						\draw[graph] (leftv)--(-1.30,0.58);
						\draw[graph] (leftv)--(-1.30,-0.42);
						
						\draw[graph] (rightv)--(1.30,0.58);
						\draw[graph] (rightv)--(1.42,-0.47);
						
						% Blue crossings
						\draw[bluecrossing]
						(-1.30,0.53)--(-0.62,0.08);
						
						\draw[bluecrossing]
						(-1.30,-0.38)--(-0.62,0.08);
						
						% Red crossings
						\draw[redcrossing]
						(0.62,0.08)--(1.34,0.53);
						
						\draw[redcrossing]
						(0.62,0.08)--(1.47,-0.45);
						
						% Vertices and label
						\node[vertex] at (leftv) {};
						\node[vertex] at (rightv) {};
						\node[lab] at (0,0.34) {$e$};
						
					\end{scope}
					
					%================================================
					% Upper right: edge e'
					%================================================
					
					\begin{scope}[shift={(9.30,0)}]
						
						% Dashed neighborhood
						\draw[disk] (0,0) ellipse (1.70 and 1.22);
						
						% Vertices
						\coordinate (upperv) at (0,0.28);
						\coordinate (lowerv) at (0,-0.30);
						
						% Edge e'
						\draw[graph] (upperv)--(lowerv);
						
						% Adjacent edges
						\draw[graph] (upperv)--(-0.72,0.94);
						\draw[graph] (upperv)--(0.72,0.94);
						
						\draw[graph] (lowerv)--(-0.72,-0.92);
						\draw[graph] (lowerv)--(0.72,-0.92);
						
						% Blue crossings
						\draw[bluecrossing]
						(-0.76,0.90)--(-0.06,0.26)
						--(-0.06,-0.28)--(-0.76,-0.90);
						
						% Red crossings
						\draw[redcrossing]
						(0.06,0.26)--(0.76,0.90);
						
						\draw[redcrossing]
						(0.06,0.26)--(0.06,-0.28)
						--(0.76,-0.88);
						
						% Vertices and label
						\node[vertex] at (upperv) {};
						\node[vertex] at (lowerv) {};
						\node[lab,anchor=west] at (0.13,0) {$e'$};
						
					\end{scope}
					
					%================================================
					% Lower diagram: collapsed edge
					%================================================
					
					\begin{scope}[shift={(4.65,-2.75)}]
						
						% Dashed neighborhood
						\draw[disk] (0,0) ellipse (1.70 and 1.22);
						
						% Central vertex
						\coordinate (v) at (0,0);
						
						% Four adjacent edges
						\draw[graph] (v)--(-0.72,0.70);
						\draw[graph] (v)--(-0.72,-0.70);
						
						\draw[graph] (v)--(0.72,0.70);
						\draw[graph] (v)--(0.72,-0.70);
						
						% Blue crossings
						\draw[bluecrossing]
						(-0.76,0.66)--(-0.05,0);
						
						\draw[bluecrossing]
						(-0.76,-0.67)--(-0.05,0);
						
						% Red crossings
						\draw[redcrossing]
						(0.05,0)--(0.76,0.66);
						
						\draw[redcrossing]
						(0.05,0)--(0.76,-0.66);
						
						\node[vertex] at (v) {};
						
					\end{scope}
					
					%================================================
					% Arrows
					%================================================
					
					% Whitehead move
					\draw[doublearrow] (2.15,0.25)--(7.15,0.25);
					
					\node[lab] at (4.65,0.61) {Whitehead move};
					
					% Collapsing arrows
					\draw[arrow] (1.58,-0.94)--(2.42,-1.56);
					\draw[arrow] (7.72,-0.94)--(6.88,-1.56);
					
				\end{tikzpicture}%
			}
			
			\caption{Whitehead move on $e$: left-transverse (blue) and
				right-transverse (red) crossings at the endpoints of $e$.}
			\label{fig:Whitehead_move_length_compare}
		\end{figure}
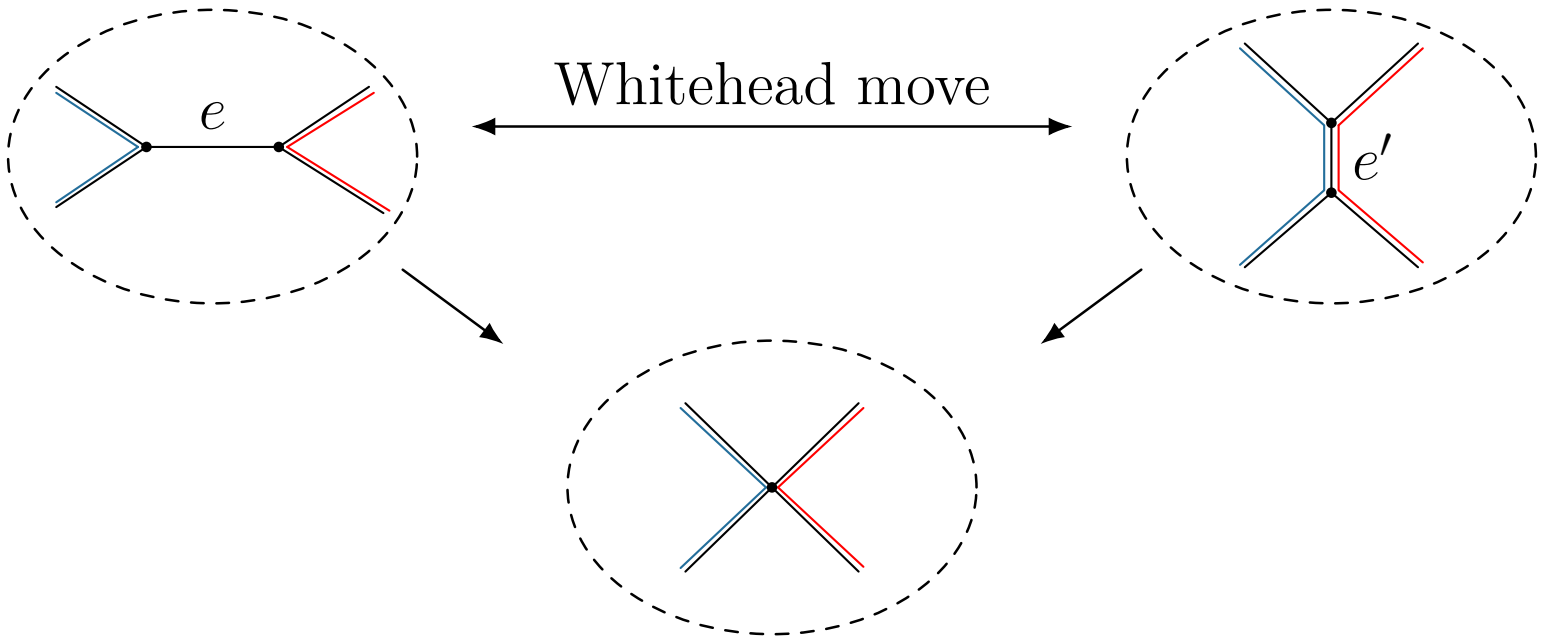
		where $\epsilon_0$ is defined in Fact \ref{fact:Bers_const}. Interchanging the roles of $G,G_1$ gives
		\begin{equation}
			d_{\mathrm{L}}(\Pi(G),\Pi(G_1))\le \frac{4}{\epsilon_0}d_{\mathrm{L}}(\sigma,\tau)+\frac{2}{\epsilon_0}D_{1}.
			\label{equ:Amove_graph_d_L_bound} 
		\end{equation}
		
		There is a topological constant $N=N(g)$ such that after at most $N$ such $A$-moves on curves in $\Gamma\setminus\Gamma'$, $G$ is transformed into a graph $G'$ so that there is a graph isomorphism $h:G'\to H$ matching the dual edges to $\Gamma\cap \Gamma'$. Let $e\in E(G')$ and $e'=h(e)$.
		
		If $e'$ is dual to some $[\alpha]\in \Gamma\cap \Gamma'$, then $	|\ell_{e}-\ell_{e'}|\le 2d_{\mathrm{L}}(\sigma,\tau)$ and hence
		\begin{equation}
			\frac{\ell_{e'}}{\ell_{e}}\le \frac{\ell_{e}+2d_{\mathrm{L}}(\sigma,\tau)}{\max(\ell_{e},2\epsilon_0)}\le 1+\frac{1}{\epsilon_0}d_{\mathrm{L}}(\sigma,\tau).
			\label{equ:common_curve_ratio_}	
		\end{equation}
		
		If $e'$ is not dual to any $[\alpha]\in \Gamma\cap \Gamma'$, applying (\ref{equ:ell_non_common_le_2dL}) gives 
		\begin{equation}
			\frac{\ell_{e'}}{\ell_{e}}\le \frac{2d_{\mathrm{L}}(\sigma,\tau)+D_1}{2\epsilon_0}\le 1+\frac{1}{\epsilon_0}d_{\mathrm{L}}(\sigma,\tau)+\frac{D_1}{2\epsilon_0}.
			\label{equ:noncommon_curve_ratio_}
		\end{equation}
		Since $\vol(G')/\vol(H)\le \max_{e}\ell_{e}/\ell_{e'}$, we have
		\[	   \exp(d_{\mathrm{Th}}(\Pi(G'),\Pi(H)))\le \max_{e}\frac{\ell_{e'}}{\ell_{e}}\frac{\vol(G')}{\vol(H)} \le  \max_{e}\frac{\ell_{e'}}{\ell_{e}}\cdot\max_{e}\frac{\ell_{e}}{\ell_{e'}}.
		\]
		By symmetry, combining this with (\ref{equ:common_curve_ratio_}) and (\ref{equ:noncommon_curve_ratio_}) yields
		\[
		d_{\mathrm{L}}(\Pi(G'),\Pi(H))\le \frac{2}{\epsilon_0} d_{\mathrm{L}}(\sigma,\tau)+\frac{D_1}{\epsilon_0}.
		\]
		Putting this with (\ref{equ:Amove_graph_d_L_bound}) together, we obtain the desired inequality
		\[
		d_{\mathrm{L}}(\Pi(G),\Pi(H))\le \frac{4N+2}{\epsilon_0}d_{\mathrm{L}}(\sigma,\tau)+\frac{2N+1}{\epsilon_0}D_{1}.\qedhere
		\]
	\end{proof}
	\begin{remark}
		It remains unclear whether the comparison extends to \tec space and Outer space, primarily because a homeomorphism between hyperbolic surfaces does not canonically induce a homotopy equivalence between the dual graphs of their shortest pants decompositions.
	\end{remark}
	
	Nevertheless, despite having dense image, $\widehat{\Psi}$ is \textit{not} a quasi-isometry for every $g\ge 2$ since its fiber in $\M_{g}$ has unbounded diameter. To see this, given a cubic graph $G\in \G_{g}$ without edges of length less than $2\arcsinh 1$, the ray $\{t\,G\}_{t\ge 1}$ lies in $\Psi(\M_{g})\subset \G_{g}$ and is unbounded with respect to $d_{\mathrm{GH}}$. By Theorem \ref{thm:dgh_le_dl} and Lemma \ref{lem:cor_thickthin_decom}, the fiber of $\widehat{\Psi}$ at $\Pi(G)$ is unbounded with respect to $d_{\mathrm{L}}$.

	%  BibTeX References
	\bibliographystyle{plain}
	\bibliography{main.bib}
	%\nocite{*} %List no cited references
	
\end{document}